\documentclass{article}
\usepackage{graphicx} 
\usepackage[english]{babel}
\usepackage[utf8]{inputenc}
\usepackage[T1]{fontenc}
\usepackage[a4paper, margin=1in]{geometry}
\usepackage{framed}
\usepackage[framemethod=tikz]{mdframed}
\usepackage{xcolor}
\usepackage[most]{tcolorbox}
\usepackage{todonotes}
\usepackage{color}

\usepackage{hyperref}
\hypersetup{
    unicode=false,          
    colorlinks=true,        
    linkcolor=blue,         
    citecolor=purple,       
    filecolor=magenta,      
    urlcolor=cyan           
}

\usepackage{amsthm}
\usepackage{amsmath}
\usepackage{amssymb}
\usepackage{amsfonts}
\usepackage{mathrsfs}
\usepackage{mathtools}
\usepackage{verbatim}
\usepackage{footnote}

\usepackage{algorithm}
\usepackage{algorithmicx}
\usepackage[noend]{algpseudocode}
\newcommand{\m}{\mathcal}

\usepackage{lineno}
\usepackage{caption}
\usepackage{enumerate}

\usepackage{tikzsymbols}
\usepackage{thmtools,thm-restate}
\usepackage{nicefrac}

\usepackage{subcaption}
\usepackage{makecell}
\usepackage{pdfpages}
\usepackage{multirow}
\usepackage{tabularx}
\usepackage{float}
\usepackage{booktabs}

\usepackage[capitalize, nameinlink]{cleveref}
\usepackage[section]{placeins}
\crefname{theorem}{Theorem}{Theorems}
\Crefname{lemma}{Lemma}{Lemmas}
\Crefname{invariant}{Invariant}{Invariants}
\Crefname{claim}{Claim}{Claims}
\Crefname{observation}{Observation}{Observations}
\Crefname{@algorithm}{Algorithm}{Algorithms}
\Crefname{figure}{Figure}{Figures}
\crefname{appendix}{Appendix}{Appendices}
\Crefname{appendix}{Appendix}{Appendices}

\newtheorem{theorem}{Theorem}[section]

\newtheorem{lemma}[theorem]{Lemma}
\newtheorem{definition}[theorem]{Definition}

\newtheorem{claim}[theorem]{Claim}
\newtheorem{conjecture}[theorem]{Conjecture}

\newcommand{\ff}{\mathcal{F}}

\newcommand{\gauss}[2]{\genfrac{[}{]}{0pt}{}{#1}{#2}}
\newcommand{\gr}[2]{\mathbf{Gr}\big({#1},\mathbb{F}_q^{#2}\big)}

\title{Erd\H{o}s Matching Theorem for vector spaces}
\author{
Elizaveta Iarovikova\thanks{Moscow Institute of Physics and Technology;
E-mail: \url{liza.fm@yandex.ru}} \and
Andrey Kupavskii\thanks{Moscow Institute of Physics and Technology,
Saint-Petersburg State University, Innopolis University;
E-mail: \url{kupavskii@ya.ru}}}

\begin{document}

\maketitle

\begin{abstract}
Let $\ff$ be a family of $k$-dimensional subspaces of $\mathbb{F}_q^n$ that does not contain $s+1$ subspaces, whose sum is direct. For all values of $n,k,s,q$, we prove a vector space analogue of the Erd\H{o}s Matching Conjecture: the largest such $\ff$ is isomorphic to either a family of all $k$-subspaces of a fixed $((s+1)k-1)$-dimensional space or to a family of all $k$-subspaces that intersect a fixed $s$-dimensional space. This confirms a conjecture recently proposed  by Feng, Shangguan, Yang and Zhang.
\end{abstract}

\section{Introduction}
In this paper, we continue a line of research that studies extremal questions for families of subspaces in a vector space over a finite field. Let us start with the  classical extremal questions for families of sets.

One of the cornerstones of   extremal set theory is the Erd\H{o}s--Ko--Rado theorem. A family of sets (subspaces) is called \textit{intersecting} if any two of its members have non-empty intersection.

\begin{theorem}[Erd\H{o}s--Ko--Rado theorem \cite{erdos1961intersection}]\label{thm:ekr}
    Let $n \ge 2k$ and $k \ge 1$. If $\ff$ is an intersecting family of $k$-element subsets of an $n$-element set, then $$|\ff| \le {n-1 \choose k-1}.$$ For $n > 2k$, equality holds if and only if $\ff$ consists of all $k$-sets containing a fixed element. For $n = 2k$, equality holds if and only if $\ff$ contains exactly one set from each complementary pair.
\end{theorem}
Since the 1960s, many related questions, variants, generalizations were studied. One notable line of research concerns $t$-intersecting families. After several partial results \cite{F1, W, FF3} by Frankl, Wilson, and Frankl and F\"uredi, a complete $t$-intersection theorem for $k$-sets was proved by Ahlswede and Khachatrian \cite{AK}, confirming the conjecture of Frankl \cite{F1}.

Another classical line of research extending the EKR theorem originates from a 1965 paper \cite{erdos1965problem} by Erd\H os. For a family $\ff$, its {\it matching number} is the maximum number of pairwise disjoint members. Erd\H os \cite{erdos1965problem} asked, how large a family of $k$-sets can be if its matching number is $s$. Note that the case $s = 1$ deals with intersecting families and is covered by the Erd\H{o}s--Ko--Rado theorem.

\begin{conjecture}[Erd\H{o}s Matching Conjecture]
    Let $k, s \ge 1$ and $n \ge (s+1)k$. If a family $\ff$ of $k$-element subsets of an $n$-element set has matching number at most $s$, then $$|\ff| \le \max\left\{{(s+1)k-1 \choose k}, \:{n \choose k} - {n-s\choose k}\right\}.$$
\end{conjecture}

The two terms count all $k$-sets contained in a fixed $((s+1)k-1)$-set and all $k$-sets meeting a fixed $s$-set, respectively. 
The conjecture for $k=2,3$ was settled by Erd\H{o}s and Gallai \cite{gallai1959maximal}, Łuczak and Mieczkowska \cite{luczak2014erdHos} and Frankl \cite{frankl2017maximum}. For general $s,k$, the papers of Frankl and Kupavskii \cite{frankl2022erdHos}, Frankl \cite{frankl2017proof} and  Kolupaev and Kupavskii~\cite{kolupaev2023erdHos} until recently held the best bounds on the  range of parameters for which the conjecture is known. A very recent result of, Chi, Sun and Wang \cite{chi2026proof} gives a proof of the conjecture for each fixed $k\ge 3$ and all values of $n$, as long as $s\ge s_0(k)$.\\

Extremal results for families of sets often have natural analogues in the setting of vector spaces. The translation is as follows. Subsets of size $k$ are replaced by $k$-dimensional subspaces of $\mathbb{F}_q^n$.\footnote{Throughout the text, $\mathbb F_q$ is a field with $q$ elements, and thus $q$ is a prime power.} A family of subspaces is {\it intersecting} if any two of its subspaces contain a nonzero vector  in their intersection ({\it intersect non-trivially}). We write $\mathbf{Gr}(k, V)$ for the family of $k$-dimensional subspaces of $V$ and $\gauss nk_q = |\gr kn|$. A {\it line} is a one-dimensional vector subspace.

The vector space analogue of the Erd\H os--Ko--Rado theorem has a rather complicated history. It was first studied by Hsieh in \cite{hsieh1975}. In the series of works by Hsieh \cite{hsieh1975}, Greene, Kleitman \cite{greene} and Deza and Frankl \cite{deza-frankl} the following theorem was obtained.

\begin{theorem}[Hsieh (1975); Greene, Kleitman (1978), Deza, Frankl (1983); Newman and Godsil (2003), Newman (2004)]\label{thm:EKR-vec}
    Let $n \ge 2k, k \ge 1$. If $\mathcal{F} \subset \gr kn$ is intersecting, then $$|\mathcal{F}| \le \gauss{n-1}{k-1}.$$
    Moreover, if $n > 2k$, the equality holds if and only if $\ff$ consists of all $k$-dimensional subspaces containing a fixed line. 
    If $n = 2k$, the equality holds if and only if either $\ff$ consists of all $k$-dimensional subspaces containing a fixed line or $\ff$ consists of all $k$-dimensional subspaces contained in a fixed hyperplane.
\end{theorem}

Hsieh proved the upper bound for $n \ge 2k+1$ if $q \ge 3$ and for $n \ge 2k+2$, if $q \ge 2$. Later Greene and Kleitman proved the bound for $k\mid n$, i.e. they settled the case $n = 2k$ for arbitrary $q$. Then, Deza and Frankl deduced Theorem \ref{thm:EKR-vec} from the result of Greene and Kleitman. Frankl and Wilson \cite{FW86} also studied a similar problem for {\it $t$-intersecting families}, i.e., families in which any two members intersect in a $t$-dimensional subspace.

The description of the equality cases in Theorem \ref{thm:EKR-vec} was claimed in \cite{FW86} but first appears in literature in a paper \cite{godsil06} by Newman and Godsil for $n > 2k$. Lastly, the description of extremal examples in the case $n=2k$ is proved by Newman in \cite{newman04}. \\

There are two possible ways to generalize from intersections to matchings in vector spaces. In \cite{ihringer2021remarks}, Ihringer defined a matching to be a collection of subspaces in which $F_i \cap F_j = \{\vec 0\}$ for all $i \neq j$. Write $\nu'(\ff)$ for the largest size of such a collection in $\ff$. He then showed that, in a certain parameter range, the largest family with $\nu'(\ff)\le s$ is a union of $s$ intersecting families. 

Another, and possibly a more natural, extension of the notion of a matching to vector spaces is as follows. We say that subspaces $S_1,\ldots, S_\ell$ form a matching if their sum is direct (they are in general position): $\dim(S_1\cup\ldots\cup S_\ell)= \sum \dim S_i.$  We denote the largest size of a matching in $\ff$ by $\nu(\ff)$. This stronger notion of matching, as well as a related notion of a sunflower in vector spaces, was introduced by Ihringer and Kupavskii in \cite{IK2}.

Feng, Shangguan, Yang and Zhang~\cite{feng2026erdhosmatchingconjecturevector} proposed an analogue of the Erd\H{o}s Matching Conjecture for vector spaces with the latter notion of a matching. 
\begin{conjecture}\label{conj1}
    For every $s, k \ge 1$, $n \ge (s+1)k$ and a prime power $q$, if $\ff \subset \gr kn$ satisfy $\nu(\ff)\le s$, then $$|\ff| \le \max\left\{\gauss{(s+1)k-1}{k}, \:\gauss{n}{k} - q^{ks}\gauss{n-s}{k}.\right\}$$
\end{conjecture}
The two candidate extremal families are: all $k$-subspaces of a fixed $((s+1)k-1)$-space and  all $k$-subspaces meeting a fixed $s$-space. Feng, Shangguan, Yang and Zhang~\cite{feng2026erdhosmatchingconjecturevector} proved the conjecture for $k=2$, for $n=(s+1)k$, and for $n \ge (2s+1)k-s+1$.

In this paper, we confirm Conjecture~\ref{conj1} for all possible values of $n, k, s,q$, as well as describe all extremal examples.

\begin{theorem}\label{thm:main}
Let $k,s$ be positive integers, let $n\ge(s+1)k$, and let $q$ be a prime power. If $\ff\subset\gr kn$ satisfies $\nu(\ff)\le s$, then
$$ |\ff|\le\max\left\{\gauss{(s+1)k-1}{k},\;
 \gauss nk-q^{ks}\gauss{n-s}{k}\right\}. $$

Equality is only possible when $\ff$ is either the family of all $k$-dimensional subspaces that non-trivially intersect a fixed $s$-dimensional $S \subset \mathbb{F}_q^n$ ({\it type 1}), or if $\ff = \mathbf{Gr}(k, S)$ for some $((s+1)k-1)$-dimensional subspace $S \subset \mathbb{F}_q^n$ ({\it type 2}).
\end{theorem}

If $k=1$, the extremal examples are of type 2.  If $s = 1, k \ge 2$, then, by Theorem \ref{thm:EKR-vec}, if $n = 2k$, then both types  are extremal; and if $n > 2k$, then (only) type 1 is extremal. If $s\ge 2, k\ge2$ and $n < sk+s+k-1$, then  type 2 is extremal.  If $s\ge 2, k\ge2$ and $n \ge sk+s+k-1$, then  type 1 is extremal. See Lemmas~\ref{lemma:comparison-a-b} and~\ref{lemma:comparison-a-b-2} for the comparisons of sizes of the two families.

One of the key tools for the proof is the subspace spread approximation method. It was first developed for sets by Kupavskii and Zakharov in \cite{KZ2024} and later transferred to the vector space setting by Ihringer and Kupavskii in \cite{IK2026}. In order to obtain our result, we needed to revisit and sharpen this method.

Cases $k=1, 2$ and $s=1$ follow from earlier works, and thus we assume that $k\ge 3$ and $s\ge 2$ in what follows. The extremal result is derived from stability results. In the main part of the paper we treat the case $q \ge 5$, which is the least technical but already contains all the proof ideas. Then, in Appendix, we separately treat the case $q \in \{3, 4\}$ and then $q=2$. The case $q=3,4$ has essentially the same proof, but requires more care in the calculations. A more careful combination and analysis of essentially the same ideas is then used to settle the most technically challenging case $q=2$.

In Section \ref{sec:notation} we introduce notation and preliminaries; in Section \ref{sec:largest-families} we study two possible extremal families and compare their sizes. Sections \ref{sec:decomposition}, \ref{sec:upper} and \ref{sec:lower} and Appendix \ref{app:stabillity} contain all the preparatory work for the proof of the stability theorem. We prove the stability theorem and derive the main theorem from it in Section \ref{sec:proof-main}. In appendices \ref{sec:3and4} and \ref{sec:ord2} we complete the proof of the main theorem for $q\in\{2, 3, 4\}$.\\

\noindent \textbf{Acknowledgment of AI usage:}
The original proof obtained by the authors worked for $q$ larger than some absolute constant. Then the AI model (ChatGPT Astra 6) was used to tighten all the calculations, which made the proof work for $q \ge 3$ without any new combinatorial ideas. Then it used a more careful combination of the ideas of the authors to prove the case $q=2$. In general, it followed the same strategy as for $q \ge 3$. 

\section{Notation and preliminaries}\label{sec:notation}

We transfer standard extremal set-theoretic notation to the domain of vector spaces. Given a family of subspaces $\mathcal C\subset \bigcup_{i=0}^n\mathbf{Gr}(i, \mathbb F^n_q)$, a subspace $X$ and a family of subspaces $\mathcal X$, define 
\begin{align*}\mathcal C(X)&:=\{S/X: S\in \mathcal C, X\subset S\},\\
\mathcal C[X]&:=\{S: S\in \mathcal C, X\subset S\},\\
\mathcal C[\mathcal X]&:=\bigcup_{X\in \mathcal X}\mathcal C[X].\end{align*}

Throughout the paper, $A\subset B$ denotes containment,  not necessarily proper, for both sets and subspaces. Proper containment will always be stated explicitly.

\subsection{Gaussian coefficients}

\begin{definition}
    Let $q$ be a prime power and let $n \ge  k \ge  0$. We denote by $\gauss{n}{k}_q$ the number of $k$-dimensional subspaces in $\mathbb F_q^n$. We omit the subscript $q$ when the field is clear from the context. We also write $[k] = [k]_q$ for $\gauss k 1_q$.
\end{definition}

For $n \ge k \ge 0$, we have  $$\gauss{n}{k}_q = \frac{(q^n - 1)\cdot(q^n -q) \cdot\ldots\cdot(q^n-q^{k-1})}{(q^k - 1)\cdot (q^k -q) \cdot \ldots \cdot (q^k - q^{k-1})}= \prod_{j=0}^{k-1}\frac{q^n-q^j}{q^k-q^j} = \prod_{j=1}^k\frac{q^{n-k+j}-1}{q^j-1}.$$ 
If $k < 0$ or $k > n$, then $\gauss nk_q$ is set to be $0$.
The following lemma is similar to \cite[Lemma 2.3]{IK2026}.

\begin{lemma}\label{lemma:gauss}
  Let $a \geq b \geq 0, a\ge 1$ be integers and $q$  a prime power. Then
  \begin{enumerate}
   \item $q^{a-1} \leq [a] \leq \frac{q}{q-1} \cdot q^{a-1} \le 2q^{a-1}$;
   \item $q^{b(a-b)} \leq \gauss{a}{b} \leq \prod_{r=1}^b(1-q^{-r})^{-1} \cdot q^{b(a-b)} \leq \frac{q^2}{q^2-q-1}q^{b(a-b)}$;
   \item for $q \ge 3$ we have $\gauss ab \le \frac{q^2}{q^2-q-1}q^{b(a-b)} \le \frac{q-1}{q-2}q^{b(a-b)}$.
\end{enumerate}
   
\end{lemma}

\begin{proof}
    The first sequence of inequalities follows from $[a] = \frac{q^a-1}{q-1}$. 

    The lower bound on $\gauss ab$ follows from the product formula above. We also have \begin{align*}\gauss ab &=\prod_{j=1}^b\frac{q^{a-b+j}-1}{q^j-1} \le \prod_{j=1}^b\frac{q^{a-b}}{(1-q^{-j})} = q^{b(a-b)} \prod_{j=1}^b(1-q^{-j})^{-1} \le \\& \le q^{b(a-b)}(1-q^{-1})^{-1}\left(1 - \sum_{j=2}^{\infty}q^{-j}\right)^{-1} = q^{b(a-b)}\cdot\frac{q^2}{q^2-q-1}\end{align*}

    Part 3 follows from the fact that $q^2/(q^2-q-1) \le (q-1)/(q-2)$ for $q \ge 3$.
\end{proof}

\subsection{Spread approximation procedure}\label{subsec:spread}
Let us recall the notion of subspace-spreadness introduced by Ihringer and Kupavskii in \cite{IK2026}.

\begin{definition}
    Given a family of subspaces $\mathcal C\subset\bigcup_{i=0}^k\mathbf{Gr}(i, \mathbb F^n_q)$ and a real number $r\ge 1$, we say that $\mathcal C$ is {\it $r$-subspace-spread} if for any $i\in \{1,\ldots, k\}$ and any subspace $X$ of dimension $i$ we have
$$|\mathcal C(X)|< r^{-i}|\mathcal C|.$$ 
\end{definition}

We need the following lemma that guarantees the existence of spread restricted subfamilies in sufficiently large families.

\begin{lemma}[\cite{IK2026}, Lemma 3.1]\label{lemma:spreadbound}
    Given $r\ge 1$, if $\mathcal C\subset \bigcup_{i=1}^k\mathbf{Gr}(i, \mathbb F^n_q)$ is a family of subspaces of size $>r^k$, then there exists a subspace $X$ such that $|\mathcal C(X)|>1$ and $\mathcal C(X)$ is $r$-subspace-spread.
\end{lemma}

We will also introduce a peeling procedure similar to the one used in \cite{IK2026}. 

Starting from a family $\m C_k :=\ff \subset \gr kn$, for each $i = k, k-1, \ldots, 1$ do the following:
\begin{itemize}
    \item Put $\m C :=\m C_i$
    \item If there is a non-zero subspace $X$ that is a strict subspace of some space in $\m C$ and $\m C(X)$ is $[si]$-subspace-spread, replace $\m C[X]$ with $X$, i.e. $\m C := (\m C\setminus \m C[X]) \cup\{X\}$. Repeat this step until no such $X$ remains.
    \item Output $\m W_{i} := \m C \cap \gr{i}{n}$ and $\m C_{i-1} = \m C \setminus \m W_i$.
\end{itemize}

Note that this process terminates, because each replacement strictly decreases the sum of dimensions of the members of $\m C$. Also, the family $\m C$ always has the \textit{antichain} property, i.e. it has no two members one of which is strictly included in another.

We now analyze the families obtained during the peeling procedure.

\begin{lemma}\label{lemma:peeling}
    Let $\ff \subset \gr kn$ be a family satisfying $\nu(\ff) \le s$. Then the following holds for each $i=k,k-1,\ldots, 1$.

    \begin{enumerate}
        \item[i.] We have $\m F= \m F[\m C_{i}]\cup \bigcup_{j=i+1}^k \m F[\m W_j].$
        \item[ii.] We have $\m C_{i-1} \subset \bigcup_{j=1}^{i-1} \mathbf{Gr}(j, \mathbb{F}_q^n)$ and $\m W_i\subset\mathbf{Gr}(i, \mathbb{F}_q^n)$. Moreover, $\nu(\m C_{i-1} \cup \m W_i) \le s$. Furthermore, for the family $\m C_{i-1}\cup \m W_i$ there is no non-zero subspace $X$, properly contained in a member of $\m C_{i-1}\cup \m W_i$, for which $(\m C_{i-1}\cup \m W_i)(X)$ is $[si]$-subspace-spread.
        \item[iii.] $|\m W_i|\le [si]^i$.
    \end{enumerate}
\end{lemma}

\begin{proof}
    Assertion i and the conditions on the dimensions of subspaces in $\m C_{i-1}$ and $\m W_i$ follow  from the procedure by induction. For the last part of ii, the existence of such $X$  contradicts the assumption that the stopping condition from the procedure was already met.

    To complete the proof of ii, we need to verify the matching number conclusion. By induction, it is enough to verify that the matching number property is maintained through one simplification step. Namely, it is enough to show that if $\m C \subset \bigcup_{j=1}^{i} \gr j n$, $\nu(\m C)\le s$, and $X$ is a proper subspace of some member of $\m C$ such that $\m C(X)$ was $[si]$-spread, then $\nu((\m C\setminus \m C[X]) \cup\{X\})\le s$. Arguing indirectly, assume that the sum of $X, F_1, \ldots, F_s$ is direct. Recall that $X,F_1,\ldots,F_s$ form an antichain, and thus $F_i$ lie in $\m C\setminus \m C[X]$. 

    Let $\ell$ be a $1$-dimensional subspace of $F_1 + F_2 + \ldots + F_s$ that is contained in the largest number of members of $\m C[X]$. Every subspace $F_0\in \m C[X]$ intersects $F_1 + F_2 + \ldots + F_s$, otherwise the collection $\{F_0, F_1, \ldots, F_s\}$ would form an $(s+1)$-matching in $\m C$.
    We have $\dim(F_1 + \ldots + F_s) \le si$, thus by averaging $$|\m C[X+\ell]|\ge [si]^{-1}|\m C[X]|.$$
    By $[si]$-spreadness of $\m C(X)$ we have $$|\m C[X + \ell]| < [si]^{-1}|\m C[X]|,$$ which implies that there is a subspace $F_0\supset X$, such that $F_0\in \mathcal C$ and $F_0,\ldots, F_s$ form an $(s+1)$-matching in $\mathcal C$,  a contradiction.

    It remains to prove iii. By ii, the family $\m W_i$ contains no $(s+1)$-matching. Let $F_1, F_2, \ldots, F_t$ be its largest matching. Every other member of $\m W_i$ intersects $F_1 + F_2 + \ldots + F_t$.

    Let $\ell$ be a one-dimensional subspace of $F_1 + F_2 + \ldots + F_t$ that is contained in the largest number of elements of $\m W_i$. Note that $\dim(F_1 + \ldots + F_t) \le si$. By averaging, we have $|\m W_i[\ell]|\ge [si]^{-1}|\m W_i|$. For \(i=1\), we have \(|\mathcal W_i[\ell]|\le1\), and, therefore, $|\m W_i| \le [si] = [s]$. Suppose \(i\ge2\). If \(|\mathcal C(\ell)|>[si]^{i-1}\), then \(\ell\notin\mathcal C\) by the antichain property.  Thus the members of \(\mathcal C(\ell)\) have dimensions between \(1\) and \(i-1\). Applying Lemma \ref{lemma:spreadbound} in the quotient modulo \(\ell\), we obtain a subspace \(Y\supseteq\ell\) such that \(\mathcal C(Y)\) is \([si]\)-spread and has more than one member. Hence \(Y\) is properly contained in a member of \(\mathcal C\), contrary to (2). Therefore \(|\mathcal W_i[\ell]|\le|\mathcal C(\ell)|\le[si]^{i-1}\).
\end{proof}

\section{Analysis of the extremal families}\label{sec:largest-families}

Throughout this section, we assume that the ambient dimension $n$ satisfies $n \ge (s+1)k$ if nothing else is specified. Recall that there are two candidate extremal families. 
$$\m A_q(k, s) = \mathbf{Gr}(k, V), \text{ where } V \subset \mathbb{F}_q^n,\ \dim V = (s+1)k-1;$$
$$\m B_q(n, k, s) = \left\{F \in \gr kn : \dim (F\cap V) \ge 1\right\}, \text{ where } V \subset \mathbb{F}_q^n,\ \dim V = s.$$ We have $\nu(\m A_q(k,s)) \le s$ and $\nu(\m B_q(n, k,s)) \le s$.

\subsection{The largest families}
We first bound the sizes of these examples.

\begin{claim}\label{claim:A-size}
    Let $k, s$ be positive integers and $q$ be a prime power. Then we have $|\m A_q(k,s)| = \gauss{(s+1)k - 1}{k}$.
    Moreover, the following bounds hold: $$q^{sk^2-k} \le |\m A_q(k,s)| \le \frac{q^2}{q^2-q-1}q^{sk^2-k}.$$
\end{claim}

\begin{proof}
    The size of $\m A_q(k,s)$ equals $\gauss{(s+1)k - 1}{k}$ by definition, the lower and upper bounds follow from Lemma \ref{lemma:gauss}.
\end{proof}

\begin{claim}\label{claim:B-size}
    Let $n, k, s$ be positive integers and $q$ be a prime power. Then we have $|\m B_q(n,k,s)| = \gauss{n}{k}-q^{ks}\gauss{n-s}{k}$. Moreover, the following bounds hold \begin{multline*}q^{(n-k)(k-1)+s-1} \le [s]q^{(k-1)(s-1)}\gauss{n-s}{k-1}\le|\m B_q(n, k,s)| \le \\ \le[s]\gauss{n-1}{k-1} \le \frac{q^3}{(q-1)(q^2-q-1)}q^{(n-k)(k-1)+s-1}.\end{multline*}
\end{claim}

\begin{proof}
    To compute the size of $\m B_q(n, k,s)$, one should compute the number of $k$-dimensional subspaces of $\mathbb{F}_q^n$ that avoid $V$. Consider a projection $\pi: \mathbb{F}_q^n \to \mathbb{F}_q^n/V$. Each $k$-dimensional subspace of $\mathbb{F}_q^n$ that avoids $V$ is projected to some $k$-dimensional subspace of $\mathbb{F}_q^n/V$. Moreover, each of $\gauss{n-s}{k}$ members of $\mathbf{Gr}(k, \mathbb{F}_q^n/V)$ has exactly $q^{ks}$ preimages of dimension $k$ in $\mathbb{F}_q^n$. Thus the number of $k$-dimensional subspaces of $\mathbb{F}_q^n$ that avoid $V$ is exactly $q^{ks}\gauss{n-s}{k}$ and we get $$|\m B_q(n, k, s)| = \gauss{n}{k}-q^{ks}\gauss{n-s}{k}.$$
    
    To prove the upper bound, one should see that each element of $\m B_q(n, k, s)$ meets $V$ in at least one line. There are exactly $[s]$ lines, each of them is contained in exactly $\gauss{n-1}{k-1}$ members of $\gr k n$. Therefore $|\m B_q(n, k,s)| \le [s]\gauss{n-1}{k-1}.$

    To prove the lower bound, we count the number of members of $\gr kn$ that meet $V$ in a fixed line $\ell$. Consider a projection $\pi: \mathbb{F}_q^n \to\mathbb{F}_q^n/V$. Each such $k$-dimensional subspace of $\mathbb{F}_q^n$ is projected to a $(k-1)$-dimensional subspace of $\mathbb{F}_q^n/V$ and each member of $\mathbf{Gr}(k-1, \mathbb F_q^n/V)$ has exactly $q^{(k-1)(s-1)}$ lifts to $F_q^n/\ell$. Each such lift corresponds to exactly on member of $\gr kn$ that meet $V$ in exactly $\ell$. Summing over $[s]$ possible choices of line $\ell$ we get $|\m B_q(n, k,s)| \ge [s]q^{(k-1)(s-1)}\gauss{n-s}{k-1}$.
    
   The quantitative bounds follow from Lemma \ref{lemma:gauss}.
    
\end{proof}

Put $N = N(s, k)= sk+s+k-1$ and $$E_A = E_A(s, k) = sk^2-k;$$  $$E_B = E_B(n, s,k) = (n-k)(k-1)+s-1;$$ Therefore the size of $\m A_q(k,s)$ is roughly $q^{E_A}$ and the size of $\m B_q(n,k,s)$ is roughly $q^{E_B}$.  We now compare the sizes of possible largest families.

\begin{lemma}\label{lemma:comparison-a-b}
    Let $s\ge 2, k\ge 2$ be positive integers, $q \ge 3$ be a prime power. Then we have \begin{enumerate}
        \item if $n < N$, then $|\m A_q(k,s)| > |\m B_q(n, k,s)|$
        \item if $n \ge N$, then $|\m B_q(n, k,s)| > |\m A_q(k,s)|$
    \end{enumerate}
\end{lemma}

\begin{proof}
    If $n < N$, by Claims \ref{claim:A-size} and \ref{claim:B-size} we have \begin{align*}|\m B_q(n, k,s)| &\le \frac{q^3}{(q-1)(q^2-q-1)}\cdot q^{E_B} = \frac{q^3}{(q-1)(q^2-q-1)}\cdot q^{E_A + (n-N)(k-1)} \le \\&\le  \frac{q^3}{(q-1)(q^2-q-1)}\cdot q^{E_A -(k-1)} \le \\ & \le \frac {q^2}{(q-1)(q^2-q-1)} \cdot q^{E_A} < q^{E_A} \le |\m A_q(k, s)|. \end{align*} The second to last inequality is true for $q \ge 3$.
    
    If $n > N$, by Claims \ref{claim:A-size} and \ref{claim:B-size} we have \begin{align*}|\m B_q(n, k,s)| &\ge q^{E_B} = q^{E_A + (n-N)(k-1)} \ge\\ &\ge q^{E_A + (k-1)} > \frac{q^2}{q^2-q-1}\cdot q^{E_A} \ge |\m A_q(k,s)|.\end{align*} The second to last inequality holds for $k \ge 2, q \ge 3$.

    If $n = N$ we bound the ratio. $$\frac{|\m A_q(k, s)|}{|\m B_q(n, k, s)|} \le \frac{\gauss{sk+k-1}{k}}{[s]q^{(k-1)(s-1)}\gauss{sk+k-1}{k-1}} = \frac{(q^{sk}-1)/(q^k-1)}{[s]q^{(k-1)(s-1)}} < 1.$$ The last inequality follows from $$(q^{sk}-1)(q-1) < (q^s-1)(q^k-1)q^{(k-1)(s-1)},$$ which is equivalent to $$q^{sk+1}-q-q^{sk}+1 < q^{sk+1}-q^{sk-s+1}-q^{sk-k+1} + q^{(s-1)(k-1)}.$$ After simplification this inequality becomes $$1 + q^{sk-s+1}+q^{sk-k+1} < q^{sk-s-k+1}+q^{sk}+q,$$ which holds for $k \ge 2, s\ge 2$ and $q\ge 2$, because $$1 + q^{sk-s+1} + q^{sk-k+1} < q + 2q^{sk-1} \le q + q^{sk}.$$
\end{proof}

In Appendix \ref{app:stabillity} we prove that if a family $\ff$ is not isomorphic to a subfamily of $\m A_q(k,s)$, then its intersection with any family isomorphic to $\m A_q(k,s)$ is not large.

\begin{lemma}\label{lemma:stability-a}
    Let $k,s \ge 2$ be positive integers, $q\ge 3$ be a prime power. Let $\ff\subset\gr kn$ satisfy $\nu(\ff)\le s$ and let $V$ be an $((s+1)k - 1)$-dimensional subspace of $\mathbb{F}_q^n$. Assume there is $U \in \ff$ that is not contained in $V$. Then the size of $\ff' = \{F \in \ff : F \subset V\}$ satisfies  $|\ff'| \le \frac{q^2}{(q-1)(q^2-q-1)}\cdot q^{E_A-k+1}$.
\end{lemma}

A similar lemma holds for $\m B_q(n,k,s)$.

\begin{lemma}\label{lemma:stability-b}
    Let $k,s \ge 2$ be positive integers, $q \ge 3$ be a prime power and $n \ge N$. Let $\ff\subset\gr kn$ satisfy $\nu(\ff)\le s$ and let $V$ be an $s$-dimensional subspace of $\mathbb{F}_q^n$. Assume there is $U \in \ff$ that intersects $V$ trivially. Then the size of $\ff' = \{F \in \ff : \dim(F \cap V) \ge 1\}$ satisfies $|\ff'| < \frac{q^2}{(q-1)(q^2-q-1)}\cdot q^{E_B}$.
\end{lemma}

\section{Structural decomposition}\label{sec:decomposition}

In this section we consider fixed $k \ge 3, s \ge 2, n \ge (s+1)k$ and we suppose that $\ff$ is inclusion-maximal, i.e. if we add any new member to $\ff$, then it loses the property $\nu(\ff) \le s$. In particular, inclusion-maximality implies that  $\nu(\ff)=s$.

First, we simplify $\ff$ in the following way: let $\m K$ be the family of all $(k-1)$-dimensional full cores in $\ff$, i.e. $$\m K = \{G \in \gr{k-1}n : \ff[G] = \gr kn[G]\}$$

Put $\m R = \ff\setminus\ff[\m K]$. Note that $\nu(\m K) \le s$, since any $(s+1)$-matching in $\m K$ could be extended to an $(s+1)$-matching in $\ff$. Then we apply the peeling procedure from the Section \ref{subsec:spread} to $\m K$ and obtain $\m C_1, \m W_2, \m W_3, \ldots, \m W_{k-1}$ satisfying the conditions of Lemma \ref{lemma:peeling} such that $$\m K = \m K[\m C_1] \cup \bigcup_{i=2}^{k-1}\m K[\m W_i].$$ 
This gives the  following decomposition of the original family 
\begin{equation}\label{eqdecomp}\ff = \ff[\m K] \cup \m R = \ff[\m C_1]\cup \m R \cup \bigcup_{i=2}^{k-1} \ff[\m W_i].\end{equation}

By Lemma \ref{lemma:peeling} the span of the lines in $\m C_1$ has dimension at most $s$, otherwise $\nu(\m C_1) \le s$ would not hold. Thus $\ff$ consists of a family $\ff[\m C_1]$ isomorphic to a subfamily of $\m B_q(n,k,s)$ and two remainders: the upper layer $\m R$ and the lower layers  $\bigcup_{i=2}^{k-1} \ff[\m W_i]$. In the following sections we bound the sizes of  $\m R$ and $\bigcup_{i=2}^{k-1} \ff[\m W_i]$.

\section{The upper layer}\label{sec:upper}

The main goal of this section is to bound the size of the remainder $\m R$. This is also the main technical part of the proof and the part where our new structural ideas play a key role.  To bound it, we first study the properties of subspaces of members of $\m R$.

\begin{lemma}\label{lemma:extensions}
    Suppose every $(k-1)$-dimensional subspace is contained in no more than $D$ members of $\m R$.  Let $X$ be a subspace of $\mathbb{F}_q^n$ of dimension at most $k-1$. Then we have $$|\m R[X]| \le [sk]^{k-1-\dim X}D.$$ Moreover, $|\m R[X]|\le [sk]^{k - \dim X}.$
\end{lemma}

\begin{proof}
    If $X$ is not contained in any member of $\m R$, the statement is obvious. Put $F_X \in \m R$ to be a subspace containing $X$. By the definition of $\mathcal K$ and $\mathcal R$, we may also assume that there is a $k$-dimensional subspace $U \not \in \ff$ such that $X \subset U$. 

    Since $U \not \in \ff$ and $\ff$ is inclusion-maximal, there are $s$ subspaces $F_1, F_2, \ldots, F_s \in \ff$ such that their sum is direct and $$(F_1 +  \ldots + F_s)\cap U = (F_1 +  \ldots + F_s)\cap X = \{\vec 0\}.$$

    We now prove the lemma by a backwards induction on $\dim X$. If $\dim X = k-1$, the statement is obvious. Assume the statement holds for subspaces of dimension greater than $\dim X$. Every member of $\ff[X]$ meets $F_1 + \ldots + F_s$ in at least a line, hence $$|\m R[X]| \le \sum_{\ell \in \mathbf{Gr}(1, F_1 + \ldots +F_s)}|\m R[X+\ell]| \le [sk]\cdot [sk]^{k-1-\dim{(X+l)}}D\le [sk]^{k-1-\dim X}D.$$

    Moreover, it is true that any such $(k-1)$-dimensional $X$ is contained in at most $[sk]$ subspaces: any member of $\m R[X]$ meets the largest matching in at least a line, and any such line determines exactly one $k$-dimensional subspace that contains $X$. Therefore one can put $D=[sk]$ and obtain $|\m R[X]|\le [sk]^{k - \dim X}.$

\end{proof}

The lemma above bounded the size of $\m R[X]$ for arbitrary $X$. In the next lemma we study the structure of $\ff[X]$ for subspaces $X$ of dimension exactly $k-1$. 

\begin{lemma}\label{lemma:codim}
    Let $G$ be a $(k-1)$-dimensional subspace of some member of $\ff$. Then there is a subspace $A_G$ such that $$\ff[G] = \{F \in \gr kn : G \subset F \subset A_G\}.$$
    Moreover, either $G \in \m K$ or $\dim A_G \le (s+1)k-1$.
\end{lemma}

\begin{proof}
Let $\m U$ be the collection of spans of all $s$-matchings in $\ff$. By maximality of $\ff$ and the fact that $\nu(\ff) =s$, every $k$-dimensional subspace $F$ lies in $\ff$ if and only if it meets every $U \in \m U$ in at least a line.

Put $$A_G = \bigcap_{U \in \m U, U \cap G = \{\vec 0\}}(G + U).$$ If the intersection is taken over an empty set of indices, we put $A_G = \mathbb{F}_q^n$. First, $A_G$ is a subspace of $\mathbb{F}_q^n$ and by construction $G \subset A_G$. If $F \in \gr kn$ is such that $G \subset F \subset A_G$, then for all $U \in \m U$ that intersect $G$ non-trivially, $F$ also intersects them non-trivially, and for all $U \in \m U$ that intersect $G$ trivially, we have $F \subset U + G$, therefore $\dim (F \cap U) \ge 1$. Hence $\{F\in \gr kn : G \subset F \subset A_G\} \subset \ff$. Analogously, if $F \in \ff$ and $G \subset F$, then for all $U \in \m U$ such that $U \cap G = \{\vec 0 \}$, we have $F \cap U \neq \{\vec0\}$, hence $F \subset G + U$ and $F \subset A_G$.

If the intersection of the definition of $A_G$ is empty, then $G\in \mathcal K$. otherwise, a subspace $U$ has dimension $sk$, and thus $\dim A_G\le (k-1) + sk = (s+1)k - 1.$
\end{proof}

We are now ready to bound the size of $\m R$.

\begin{lemma}\label{lemma:upper-layer}
    Suppose $\ff$ is inclusion maximal and is not isomorphic to a subfamily of $\m A_q(k,s)$, $q \ge 3, k \ge 2$. Then $$|\m R| \le  \left(\frac{q^2}{(q-1)(q^2-q-1)} + \frac{k+q^{-1}}{(q-1)^k}\right)\cdot q^{E_A}.$$
\end{lemma}

\begin{proof}
    If $\m R = \varnothing$ then the statement is trivial. Choose a $(k-1)$-dimensional subspace $G$ of some member of $\m R$ that maximizes the dimension of the corresponding $A_G$. 
    By Lemma \ref{lemma:codim} we have $\dim A_G \le (s+1)k-1$. Note that every $(k-1)$-dimensional subspace that is contained in a member of $\m R$ is contained in at most  $[\dim A_G - (k-1)]$ members. Put $d =  \dim A_G - sk+1 \le k$. We have $$\dim A_G - (k-1) = d+sk-k.$$

    We partition $\m R$ into $\m R_1$, $\m R_2$ and$\m R_3$ with respect to the size of the intersection of the members of $\m R$ with $G$ and $A_G$. 
    $$\m R_1 = \{F \in \m R: \dim (F \cap A_G) \ge d \}$$
    $$\m R_2 = \{F \in \m R: \dim (F \cap A_G) < d, \, \dim(F \cap G)\ge 1\}.$$
    $$\m R_3 = \{F \in \m R: \dim (F \cap A_G) < d, \,\dim(F \cap G)=0\}.$$

    We bound their sizes separately. For $\m R_1$ we either apply Lemma \ref{lemma:stability-a} or directly count the number of $k$-element subsets whose intersection with $A_G$ is large. To bound $\m R_2$ we use the fact that each member of $\m R_2$ meets $G$ in at least a line. To bound the size of $\m R_3$, we project all its members along $G$ and bound the number of images using a spread approximation.

    \vspace{0.5cm}
    \noindent \textbf{I. Bounding the size of $\m R_1$}

    \noindent If $k = d $, then $\dim A_G = sk+k-1$ and $$\m R_1 = \m R \cap \mathbf{Gr}(k, A_G) \subset \ff \cap \mathbf{Gr}(k, A_G).$$ Since $\m R_1$ is not isomorphic to a subfamily of $\m A_q(k,s)$, there is a member of $\m R_1$ outside of $A_G$ and  Lemma \ref{lemma:stability-a} gives $|\m R_1| \le \frac{q^2}{(q-1)(q^2-q-1)}\cdot q^{E_A-k+1}$.
    
    Otherwise $k > d$ and the size of $\m R_1$ can be easily bounded using Lemma~\ref{lemma:extensions}: 
    \begin{align*}
        |\m R_1| &\le \sum_{X \in \mathbf{Gr}(d, A_G)}|\m R[X]| \le \gauss{\dim A_G}{d}[sk]^{k-d-1}[d+sk-k] = \gauss{sk + d - 1}{d}[sk]^{k-d-1}[d+sk-k] \le \\& \le \frac{q^2}{q^2-q-1}\cdot\left(\frac{q}{q-1}\right)^{k-d}\cdot q^{(sk-1)(k-1) + d+sk-k-1} = \frac{q^2}{q^2-q-1}\cdot\left(\frac{q}{q-1}\right)^{k-d}\cdot q^{E_A - (k-d)} \le \\&\le \frac{q^2}{(q-1)(q^2-q-1)}\cdot q^{E_A}.
    \end{align*} In both cases we have \begin{equation}\label{eq:r1}
        |\m R_1| \le \frac{q^2}{(q-1)(q^2-q-1)}\cdot q^{E_A}.
    \end{equation}

    \vspace{0.5cm}
    \noindent \textbf{II. Bounding the size of $\m R_2$}

    \noindent By Lemma \ref{lemma:extensions} and the fact that each member of $\m R_2$ meets $G$ in at least a line, we have 
    \begin{multline}\label{eq:r2'}|\m R_2| \le \sum_{\ell \in \mathbf{Gr}(1, G)}|\m R[\ell]| \le [k-1][sk]^{k-1} \le \frac{q}{q-1}\cdot q^{k-2}\cdot \left(\frac{q}{q-1}\right)^{k-1}\cdot q^{(k-1)(sk-1)} \le \\ \le \left(\frac{q}{q-1}\right)^kq^{k-2+sk^2-sk-k+1} =  \left(\frac{q}{q-1}\right)^kq^{E_A -(s-1)k - 1} \le \frac{q^{E_A - 1}}{(q-1)^k}.
    \end{multline}
    
    \vspace{0.5cm}
    \noindent \textbf{III. Bounding the size of $\m R_3$}

    \noindent To bound the size of $\m R_3$, consider a projection $\pi: \mathbb{F}_q^n \to \mathbb{F}_q^n/G$.
    
    \begin{claim}\label{claim:nu_P_s-1}
        For $\m P = \{\pi(R) : R \in \m R_3\}$ we have $\nu(\m P) \le s-1$.
    \end{claim}
\begin{proof}
    The family $\m P$ is also a family of $k$-subspaces. Suppose it has a matching $P_1, \ldots, P_s\in \m P$ of size $s$. Let the subspaces $F_1, \ldots, F_s \in \m R_3$ be the preimages of subspaces $P_i$ with respect to $\pi$ that also form a matching. Put $U = F_1 + \ldots + F_s$. We have $\dim U = sk$ and $\dim(U \cap G) = 0$. By definition $A_G \subset G + U$. Since $G \subset A_G$, we have $$\dim (A_G \cap U) = \dim A_G - \dim G = a = sk-k+d.$$ Therefore $$\dim((U + A_G)/A_G) = \dim U - \dim( U \cap A_G )= sk - (sk-k+d) = k-d.$$

    However for every $F_i \in \m R_3$ we have $\dim (F_i \cap A_G) \le d-1$, so the image of $F_i$ in $\mathbb{F}_q^n/A_G$ has dimension at least $k-d+1$. This is impossible since this image is contained in $(U + A_G)/A_G$. Therefore $\nu(\m P) \le s-1$.
    
\end{proof}

We apply the peeling procedure from Section \ref{subsec:spread} to $\m P$ and obtain $\m C_0, \m W_1, \m W_2, \m W_3, \ldots, \m W_{k}$ satisfying the conditions of Lemma \ref{lemma:peeling} with parameters $s-1$ and $k$ such that $$\m P = \m P[\m C_0] \cup \bigcup_{i=1}^{k}\m P[\m W_i].$$

Note that all elements of $\m C_0$ are of dimension zero, however the zero-subspace never appears during the procedure. Therefore we have $\m P = \bigcup_{i=1}^{k}\m P[\m W_i]$.

For each $i \in \{1, 2, \ldots, k\}$ every member of $\m W_i$ has at most $q^{(k-1)i}$ lifts to $\mathbb{F}_q^n$ with respect to $\pi$. Thus we have \begin{equation}\label{eq:r2''}
\begin{split}
    |\m R_3| &\le \sum_{i=1}^k\sum_{W\in\mathbf{Gr}(i, \mathbb{F}_q^n), \pi(W)\in \m W_i}|\m R[W]|\overset{\text{Lemma \ref{lemma:extensions}}}{\le} \\ & \le\sum_{i=1}^{k-1}\sum_{W\in\mathbf{Gr}(i, \mathbb{F}_q^n), \pi(W)\in \m W_i}[sk]^{k-i} + \sum_{W\in\mathbf{Gr}(k, \mathbb{F}_q^n), \pi(W)\in \m W_k}1\le \\& \le \sum_{i=1}^k q^{(k-1)i}|\m W_i|[sk]^{k-i} \le \sum_{i=1}^k q^{(k-1)i}[(s-1)i]^i[sk]^{k-i}\le \\&\le \left(\frac{q}{q-1}\right)^k\sum_{i=1}^kq^{(k-1)i + ((s-1)i-1)i + (sk-1)(k-i)} = \\& = \left(\frac{q}{q-1}\right)^k\sum_{i=1}^kq^{E_A - i((s-1)(k-i)+1)} \le \left(\frac{q}{q-1}\right)^k\sum_{i=1}^kq^{E_A - i(k-i+1)} \le \\& \le k\cdot \left(\frac{q}{q-1}\right)^k q^{E_A-k} = \frac{kq^{E_A}}{(q-1)^k}.
\end{split}
\end{equation}

Combining inequalities \eqref{eq:r1}, \eqref{eq:r2'} and \eqref{eq:r2''}, we obtain \begin{multline*}|\m R| = |\m R_1| + |\m R_2| + |\m R_3| \le \frac{q^2}{(q-1)(q^2-q-1)}\cdot q^{E_A} + \frac{q^{E_A-1}} {(q-1)^k} + k\cdot\frac{q^{E_A}}{(q-1)^k} = \\ = \left(\frac{q^2}{(q-1)(q^2-q-1)} + \frac{k+q^{-1}}{(q-1)^k}\right)\cdot q^{E_A}.\end{multline*}
\end{proof}

\section{Lower layers}\label{sec:lower}
In this subsection we bound the size of $\bigcup_{i=2}^{k-1} \ff[\m W_i]$. Recall that $N = sk+s+k-1$ is the threshold value: for $n$ below and above it the largest examples are different. 

\begin{lemma}\label{lemma:lower-layers}
Let $n\ge k\ge3$, $s\ge2$, and let $q$ be a prime power. For the families $\m W_2,\ldots,\m W_{k-1}$ obtained during the peeling procedure,
\begin{equation}\label{eq:lower-layers-bound}
 \sum_{i=2}^{k-1}|\m F[\m W_i]| \le\frac{q^2}{(q-1)^2(q^2-q-1)}q^{\max\{E_A, E_B\}-|n-N|}.
\end{equation}
\end{lemma}

\begin{proof} For each $2\le i\le k-1$, Lemma~\ref{lemma:peeling} gives $|\m F[\m W_i]|\le[si]^i\gauss{n-i}{k-i}$. By Lemma~\ref{lemma:gauss}, we have
\begin{equation}\label{eq:middleterm}
 [si]^i\gauss{n-i}{k-i} \le \frac{q^2}{q^2-q-1}\cdot\left(\frac{q}{q-1}\right)^i q^{i(si-1)+(n-k)(k-i)}.
\end{equation}

We now prove a uniform bound on the exponent.

\begin{claim}\label{claim:exponent}
For $s\ge2$, $k\ge3$ and $2\le i\le k-1$, $$ f(i):=i(si-1)+(n-k)(k-i) \le \max\{E_A, E_B\}-|n-N|-2(k-2). $$
\end{claim}

\begin{proof}
Direct expansion and the fact that $$E_A-E_B = (N-n)(k-1)$$ give
\begin{align*}  f(i)&=E_A-s(i-1)(k-i)+(n-N)(k-i)=\\&=E_B-s(i-1)(k-i)-(n-N)(i-1). \end{align*}

Use the first identity if $n \le N$ and the second if $n\ge N$, noting that $k-i$ and $i-1$ are at least one. The minimum of $(i-1)(k-i)$ on $2\le i\le k-1$ is $k-2$, attained at the endpoints.
\end{proof}

Summing \eqref{eq:middleterm} and using the first bound in the claim gives $$\sum_{i=2}^{k-1}|\m F[\m W_i]| \le \frac{q^2}{q^2-q-1} \cdot q^{\max\{E_A, E_B\}-|n-N|-2(k-2)}\sum_{i=2}^{k-1}\left(\frac{q}{q-1}\right)^{i}.$$

For $k \ge 3$ we have
\begin{align*} q^{-2(k-2)}\sum_{i=2}^{k-1}\left(\frac{q}{q-1}\right)^{i}&\le(k-2)\left(\frac q{q-1}\right)^{k-1}q^{-2(k-2)} =\\&=\frac1{(q-1)^2}(k-2)\left(\frac1{q(q-1)}\right)^{k-3} \le\frac1{(q-1)^2}.\end{align*}
This proves \eqref{eq:lower-layers-bound}.
\end{proof}

\section{Proof of the main theorem for large fields}\label{sec:proof-main}

For $q \ge 5$ we will derive the main theorem from a stability result. 

 \begin{theorem}\label{thm:stability-large-q}
     Let $k \ge 3, s \ge 2, n \ge (s+1)k$ be integers, $q \ge 5$ be a prime power. If $\ff \subset \gr kn$ satisfies $\nu(\ff) \le s$, then the following hold.
     
     \begin{enumerate}
         \item If $n<sk+s+k-1$ and $\ff$ is not isomorphic to a subfamily of $\m A_q(k,s)$, then $|\ff|<5 q^{E_A-1}$.
         \item If $n=sk+s+k-1$ and $\ff$ is not isomorphic to a subfamily of $\m A_q(k,s)$ or $\m B_q(n,k,s)$, then $|\ff|<5 q^{E_A-1} = 5q^{E_B-1}$
         \item If $n>sk+s+k-1$ and $\ff$ is not isomorphic to a subfamily of $\m B_q(n, k,s)$, then $|\ff|<5 q^{E_B-1}$
     \end{enumerate}
 \end{theorem}

In order to prove the theorem, we combine the bounds from the previous sections.

\begin{proof}[Proof of Theorem \ref{thm:stability-large-q}]

Recall the decomposition \eqref{eqdecomp}: 
$$\ff = \ff[\m K] \cup \m R = \ff[\m C_1]\cup \m R \cup \bigcup_{i=2}^{k-1} \ff[\m W_i].$$

Whenever $\ff$ is not contained in a copy of $\m A_q(k,s)$, Lemma \ref{lemma:upper-layer} gives $$|\m R| \le  \left(\frac{q^3}{(q-1)(q^2-q-1)} + \frac{qk+1}{(q-1)^k}\right)\cdot q^{E_A-1}.$$ Direct computation shows that $$\frac{q^3}{(q-1)(q^2-q-1)} \le \frac q{q-2}\le \frac 53 \ \ \ \text{and} \ \ \ \frac{qk+1}{(q-1)^k} \le \frac{3q+1}{(q-1)^3} \le \frac 14.$$
Therefore we have \begin{equation}\label{eq:r-for-large-q}|\m R| \le \frac{23}{12}q^{E_A-1}.\end{equation}

Lemma~\ref{lemma:lower-layers} gives $$\sum_{i=2}^{k-1}|\m F[\m W_i]| \le \frac{q^2}{(q-1)^2(q^2-q-1)}q^{\max\{E_A, E_B\}-|n-N|} \le \frac{q^3}{(q-1)^2(q^2-q-1)}\cdot q^{\max\{E_A, E_B\}-1}.$$ Direct computation gives $$\frac{q^3}{(q-1)^2(q^2-q-1)} \le \frac q{(q-1)(q-2)} \le \frac 5{12}.$$ Therefore, we have \begin{equation}\label{eq:layers-for-large-q}
    \sum_{i=2}^{k-1}|\m F[\m W_i]| \le \frac5{12}q^{\max\{E_A, E_B\}-1}.
\end{equation}

We distinguish three cases based on the value of $n$.

\medskip\noindent\textbf{Case I. $n<N$.}

\noindent Here $E_B\le E_A-2$. By Claim~\ref{claim:B-size}, $$|\ff[\m C_1]|\le|\m B_q(n,k,s)|\le \frac{q^3}{(q-1)(q^2-q-1)}q^{E_B} \le\frac13q^{E_A-1}.$$ Combining this with \eqref{eq:layers-for-large-q} and \eqref{eq:r-for-large-q}, $$|\ff|\le\left(\frac{23}{12}+\frac5{12}+\frac13\right)q^{E_A-1}  =\frac83q^{E_A-1}<5q^{E_A-1}.$$

\medskip\noindent\textbf{Case II. $n=N$.}

\noindent Now $E_A=E_B$. Since $\ff$ is not contained in any copy of $\m B_q(n,k,s)$, it has a member disjoint from any $s$-dimensional subspace that contains the span of lines in $\m C_1$. We may assume that this span is $s$-dimensional (if it is smaller, we add arbitrary lines). Lemma~\ref{lemma:stability-b} gives $$|\ff[\m C_1]|<\frac{q^2}{(q-1)(q^2-q-1)}q^{E_B} = \frac{q^3}{(q-1)(q^2-q-1)}q^{E_B-1} \le \frac53q^{E_B-1}.$$ Thus $$|\m F|<\left(\frac{23}{12}+\frac5{12}+\frac53\right)q^{E_B-1} =4q^{E_B-1}<5q^{E_B-1}.$$

\medskip\noindent\textbf{Case III. $n>N$.}

\noindent Here $E_A\le E_B-2$. If $\ff$ is contained in a copy of $\m A_q(k,s)$, then $$ |\ff|\le \frac{q^2}{q^2-q-1}q^{E_A} \le\frac{q}{q^2-q-1}q^{E_B-1}<q^{E_B-1}. $$
 
Otherwise \eqref{eq:r-for-large-q} applies. Since $\ff$ is not contained in a copy of $\m B_q(n,k,s)$, Lemma~\ref{lemma:stability-b} applies to $\ff[\m C_1]$ as in Case II. Together with \eqref{eq:layers-for-large-q}, these bounds give $$|\ff|<\left(\frac{23}{12}+\frac5{12}+\frac53\right)q^{E_B-1} =4q^{E_B-1}<5q^{E_B-1}.$$

This proves all three assertions.
\end{proof}

We are now ready to prove the main theorem for $k \ge 3, s \ge 2$ and $q \ge 5$. Recall that for $k=1$, $k=2$, and $s=1$ the main theorem followed from previous works. For $k \ge 3, s \ge 2$ and $q \in \{2,3,4\}$ we prove the main theorem separately in Sections \ref{sec:ord4}, \ref{sec:ord3} and \ref{sec:ord2}.

\begin{proof}[Proof of Theorem \ref{thm:main} for $q \ge 5$.]
   If $\ff$ is isomorphic to a subfamily of $\m A_q(k,s)$ or $\m B_q(n, k,s)$, the theorem follows immediately. Otherwise, by Theorem \ref{thm:stability-large-q} we have $$|\ff| < 5q^{\max\{E_A, E_B\}-1} \le \max\{|\m A_q(k,s)|, |\m B_q(n,k,s)|\}.$$ The last inequality follows from Claims \ref{claim:A-size} and  \ref{claim:B-size}.
\end{proof}

\bibliographystyle{plain}
\bibliography{ref.bib}

\newpage 
\appendix
\section*{Appendix}

\section{Stability of the largest families}\label{app:stabillity}

In this section we prove the stability lemmas claimed in \ref{sec:largest-families}.

\begin{lemma}[Lemma \ref{lemma:stability-a}]
    Let $k,s \ge 2$ be positive integers, $q\ge 3$ be a prime power. Let $\ff\subset\gr kn$ satisfy $\nu(\ff)\le s$ and let $V$ be an $((s+1)k - 1)$-dimensional subspace of $\mathbb{F}_q^n$. Assume there is $U \in \ff$ that is not contained in $V$. Then the size of $\ff' = \{F \in \ff : F \subset V\}$ satisfies  $|\ff'| \le \frac{q^2}{(q-1)(q^2-q-1)}\cdot q^{E_A-k+1}$.
\end{lemma}

\begin{proof}
    Take $T$ to be a $(k-1)$-dimensional subspace of $V$ that contains $U \cap V$. There are at most $[k-1]\gauss{sk+k-2}{k-1}$ members of $\ff'$ that meet $T$ in at least a line. 

    Let $\m R$ be the family of members of $\ff'$ that avoid $T$, i.e. $$\m R = \{F \in \ff': F \cap T=\{\vec0\}\}.$$

    Consider a projection $\pi : V \to V/T$. Every member of $\m R$ is projected to a $k$-space in $V/T$. Let $\pi(\m R) = \{\pi(F): F \in \m R\}$ be the set of all projections. Note that $\nu(\pi(\m R)) \le s-1$. Indeed, assume that there is an $s$-matching $R_1, \ldots, R_s \in \pi(\m R)$. For $i = 1, 2, \ldots, s$ consider $F_i\in \m R$ such that $R_i = \pi(F_i)$. The subspaces $U, F_1, F_2, \ldots, F_s$ form an $(s+1)$-matching in $\ff$, which is a contradiction.  Note that $$\dim V/T = (s+1)k - 1 - (k-1) = sk = ((s-1)+1)k;$$ Since the case $n = (s+1)k$ of Theorem \ref{thm:main} was proved in \cite{feng2026erdhosmatchingconjecturevector}, we have $|\pi(\m R)| \le \gauss{sk-1}{k}$. Each member of $\pi(\m R)$ has at most $q^{k(k-1)}$ preimages in $\m R$, hence \begin{align*}
    |\ff'| &\le [k-1]\gauss{sk+k-2}{k-1} +q^{k(k-1)}\gauss{sk-1}{k} \le \\&\le \frac{q}{q-1}\cdot q^{k-2}\cdot \frac{q^2}{q^2-q-1}\cdot q^{(sk-1)(k-1)} + \frac{q^2}{q^2-q-1}\cdot q^{k(k-1) + k(sk-1-k)} = \\&= q \cdot \frac{q^2}{(q-1)(q^2-q-1)}\cdot q^{E_A - (s-1)k-1} + \frac{q^2}{q^2-q-1}\cdot q^{E_A-k} \le \\&\le\frac{q^2}{(q-1)(q^2-q-1)}\cdot q^{E_A-k+1},
    \end{align*}
    where the last inequality holds because $s \ge 2$.
\end{proof}

\begin{lemma}[Lemma \ref{lemma:stability-b}]
    Let $k,s \ge 2$ be positive integers, $q \ge 3$ be a prime power and $n \ge N$. Let $\ff\subset\gr kn$ satisfy $\nu(\ff)\le s$ and let $V$ be an $s$-dimensional subspace of $\mathbb{F}_q^n$. Assume there is $U \in \ff$ that intersects $V$ trivially. Then the size of $\ff' = \{F \in \ff : \dim(F \cap V) \ge 1\}$ satisfies $|\ff'| < \frac{q^2}{(q-1)(q^2-q-1)}\cdot q^{E_B}$.
\end{lemma}

\begin{proof}
    Put $D = [sk]\gauss{n-2}{k-2}$. Let $\m L$ be the subfamily of lines in $V$ with degree larger than $D$, that is $$\m L = \{\ell \in \mathbf{Gr}(1, V) : |\ff[\ell]| > D\}.$$ Note that for any $\ell \in \mathbf{Gr}(1, V)$ we have $|\ff[\ell]| \le \gauss{n-1}{k-1}$.

    Next, we show that $\m L$ cannot be too large.

    \begin{claim}
        The dimension of the span of lines in $\m L$ does not exceed $s-1$.
    \end{claim}

    \begin{proof}
        Assume the contrary. We prove by induction that for $t=0, 1, \ldots, s$ there exist $F_1, \ldots, F_t \in \ff$ such that the sum of $U, F_1, F_2, \ldots, F_t$ is direct and $$\dim\left(V \cap(U + F_1 + \ldots +F_t)\right) = t.$$

        For $t=0$ the statement is obvious. Assume the statement was proved for $t-1$ and $F_1, \ldots, F_{t-1}$ are such that their sum together with $U$ is direct and each of them meets $V$ in exactly a line. Note that $$\dim((U+F_1 + \ldots+F_{t-1})\cap V) = t-1 < s,$$ because the sum $U + F_1 + \ldots + F_{t-1}$ is direct. Since we assumed that the span of all lines in $\m L$ has dimension $s$, there is a line $\ell\in \m L$ that is not contained in $V \cap(U + F_1 + F_2 +\ldots+F_{t-1})$. 
        
        Our goal is to choose $F_t\in \ff$ in such a way that $$F_t \cap (V + U + F_1 + \ldots + F_{t-1}) = \ell.$$ Every member of $\mathcal F[\ell]$ whose intersection with $V + U + F_1 + \ldots + F_{t-1}$ has dimension at least two contains a $2$-space in $V + U + F_1 + \ldots + F_{t-1}$ through $\ell$. Such $2$-spaces correspond to the lines in $(V + U + F_1 + \ldots + F_{t-1})/\ell$. By the induction hypothesis,
$$ \dim\bigl((V + U + F_1 + \ldots + F_{t-1})/\ell\bigr) =s+tk-(t-1)-1=s+t(k-1)\le sk. $$ 

Each $2$-space is contained in exactly $\gauss{n-2}{k-2}$ distinct $k$-spaces. Hence at most $[sk]\gauss{n-2}{k-2}$ members of $\mathcal F[\ell]$ meet  $V + U + F_1 + \ldots + F_{t-1}$ in dimension at least two. By definition of $\m L$, we have $|\mathcal F[\ell]|>[sk]\gauss{n-2}{k-2}$, so there is an appropriate choice of $F_t$. In is easy to verify that such $F_t$ satisfies the conditions of the induction. This completes the induction.

For $t=s$ we get an $(s+1)$-matching inside $\ff$, which contradicts the assumption $\nu(\ff)\le s$.
\end{proof}

    Now we show that $D$ is smaller than $\gauss{n-1}{k-1}$. Indeed, $$\frac{[sk]\gauss{n-2}{k-2}}{\gauss{n-1}{k-1}} = \frac{[sk][k-1]}{[n-1]}\overset{\text{Lemma \ref{lemma:gauss}}}{\le} 2\frac{q^{sk-1+k-2}}{q^{n-2}} \le 2\frac{q^{sk+k-3}}{q^{sk+s+k-3}} < 1.$$ In $V$, there are at most $[s-1]$ lines with degree larger than $D$. Therefore the following series of inequalities completes the proof of the lemma.
    \begin{align*}
        |\ff'| &\le [s-1]\cdot\gauss{n-1}{k-1} + ([s]-[s-1])[sk]\cdot\gauss{n-2}{k-2} \le \\ &\le \frac{q^{s-1}-1}{q-1}\cdot \frac{q^2}{q^2-q-1}\cdot q^{(n-k)(k-1)} + q^{s-1}\cdot\frac{q^{sk}-1}{q-1}\cdot\frac{q^2}{q^2-q-1}\cdot q^{(n-k)(k-2)} \le \\ &\le \frac{q^2}{(q-1)(q^2-q-1)}\cdot\left((1-q^{1-s})q^{(n-k)(k-1)+s-1} + (1-q^{-sk})q^{(n-k)(k-2)+sk + s-1}\right) = \\&= \frac{q^2}{(q-1)(q^2-q-1)}\cdot q^{E_B}\cdot\left(1-q^{1-s} + (1-q^{-sk})q^{-n + k + sk}\right) \le \\&\le \frac{q^2}{(q-1)(q^2-q-1)}\cdot q^{E_B}\cdot\left((1-q^{1-s}) + (1-q^{-sk})q^{1-s}\right) < \\& < \frac{q^2}{(q-1)(q^2-q-1)}\cdot q^{E_B}.
    \end{align*}
\end{proof}

\section{Fields of order three and four}\label{sec:3and4}

We start with a strengthening of Lemma \ref{lemma:lower-layers} which we use for all small fields. 

\begin{lemma}\label{lemma:lower-layers-small}
Let $n\ge k\ge3$, $s\ge2$, and let $q$ be a prime power. For the families $\m W_2,\ldots,\m W_{k-1}$ obtained during the peeling procedure,
\begin{equation}\label{eq:lower-layers-bound-small}
 \sum_{i=2}^{k-1}|\m F[\m W_i]| \le J(n,k,s)\le \frac{q^2}{q^2-q-1} q^{\max\{E_A, E_B\}-|n-N|}S_k(q,s) \le\frac{q^2}{(q-1)^2(q^2-q-1)}q^{\max\{E_A, E_B\}-|n-N|}.
\end{equation}
Moreover,
\begin{equation}\label{eq:Sdecay}
 S_3=\frac{q^{2-s}}{(q-1)^2},\qquad S_4=\left(\left(\frac q{q-1}\right)^2+\left(\frac q{q-1}\right)^3\right)q^{-2s},\qquad S_{k+1}\le\frac{2q-1}{q^s(q-1)}S_k\quad(k\ge3).
\end{equation}
\end{lemma}

\begin{proof} For each $2\le i\le k-1$, Lemma~\ref{lemma:peeling} gives $|\m F[\m W_i]|\le[si]^i\gauss{n-i}{k-i}$. By Lemma~\ref{lemma:gauss}, we have
\begin{equation}\label{eq:middleterm-small}
 [si]^i\gauss{n-i}{k-i} \le \frac{q^2}{q^2-q-1}\cdot\left(\frac{q}{q-1}\right)^i q^{i(si-1)+(n-k)(k-i)}.
\end{equation}

We now prove a uniform bound on the exponent.

\begin{claim}\label{claim:exponent-small}
For $s\ge2$, $k\ge3$ and $2\le i\le k-1$, $$ f(i):=i(si-1)+(n-k)(k-i) \le \max\{E_A, E_B\}-|n-N|-s(i-1)(k-i)\le \max\{E_A, E_B\}-|n-N|-2(k-2). $$
\end{claim}

\begin{proof}
Direct expansion and the fact that $E_B - E_A = (k-1)(n-N)$ gives
\begin{align*}  f(i)&=E_A-s(i-1)(k-i)+(n-N)(k-i)=\\&=E_B-s(i-1)(k-i)-(n-N)(i-1). \end{align*}

Use the first identity if $n \le N$ and the second if $n\ge N$, noting that $k-i$ and $i-1$ are at least one. The minimum of $(i-1)(k-i)$ on $2\le i\le k-1$ is $k-2$, attained at the endpoints.
\end{proof}

Summing \eqref{eq:middleterm-small} and using the first bound in the claim gives $J(n,k,s)\le \frac{q^2}{q^2-q-1} \cdot q^{\max\{E_A, E_B\}-|n-N|}S_k(q,s)$. Also
\begin{align*} S_k(q,s)&\le(k-2)\left(\frac q{q-1}\right)^{k-1}q^{-2(k-2)} =\\&=\frac1{(q-1)^2}(k-2)\left(\frac1{q(q-1)}\right)^{k-3} \le\frac1{(q-1)^2},\end{align*}
since $(k-2)2^{3-k}\le1$ for $k\ge3$. This proves \eqref{eq:lower-layers-bound-small}.

The formulas for $S_3$ and $S_4$ follow from the definition. In $S_{k+1}$, every term with $i\le k-1$ is at most $q^{-s}$ times the corresponding term of $S_k$. The new term is $\frac q{q-1} q^{-s}$ times the last term of $S_k$, proving \eqref{eq:Sdecay}.

\begin{align*}S_{k+1}(q,s)&=\sum_{i=2}^{k}\left(\frac{q}{q-1}\right)^i \cdot q^{-s(i-1)(k+1-i)} = \left(\frac{q}{q-1}\right)^kq^{-s(k-1)} + \sum_{i=2}^{k-1}\left(\frac{q}{q-1}\right)^i \cdot q^{-s(i-1)(k+1-i)} \le \\& \le \left(\frac{q}{q-1}\right)^kq^{-s(k-1)} + q^{-s}\left(\sum_{i=2}^{k-1}\left(\frac{q}{q-1}\right)^i \cdot q^{-s(i-1)(k-i)}\right) \le \\& \le \left(\frac q{q-1}\right)q^{-s}S_k(q,s) + q^{-s}S_k(q,s) = \frac{S_k(q, s)}{q^s}\left(\frac q{q-1} + 1\right) = \frac{2q-1}{(q-1)q^s}S_k(q,s)
\end{align*}
\end{proof}

\subsection{Field of order four}\label{sec:ord4}
\begin{proof}[Proof of Theorem \ref{thm:main} for $q=4$]
We start by providing a stronger lower bound for the size of $\m B_4(n,k,s)$.

\begin{claim}\label{claim:B-size-four}
    For $k \ge 3, s \ge 2, n \ge N$ we have $|\m B_4(n,k,s)| > \frac 32 4^{E_B}$.
\end{claim}
\begin{proof}
By Claim \ref{claim:B-size} and the product formula for Gaussian coefficients, we have
\begin{align*}
    \frac{|\m B_4(n,k,s)|}{4^{E_B}} &\ge \frac{[s]4^{(k-1)(s-1)}\gauss{n-s}{k-1}}{4^{(n-k)(k-1)+s-1}} = \frac{[s]}{4^{s-1}}\cdot4^{(s-1-n+k)(k-1)}\cdot\prod_{i=1}^{k-1}\frac{4^{n-s - (k-1) + i}-1}{4^{i}-1}= \\& = \frac{[s]}{4^{s-1}}\cdot4^{(s-1-n+k)(k-1)}\cdot\prod_{i=1}^{k-1}4^{n-s-k+1}\cdot\frac{1-4^{-(n-s +i- (k-1))}}{1-4^{-i}} = \\&=\frac{[s]}{4^{s-1}}\cdot \frac{\prod_{j=0}^{k-2}(1-4^{-(n-s-j)})}{\prod_{i=1}^{k-1}(1-4^{-i})}.
\end{align*}
Since $n\ge N$, the smallest exponent in the numerator is $n-s-k+2\ge sk+1$. Using $\prod_i(1-x_i)\ge1-\sum_i x_i$ for $0\le x_i\le1$, we obtain
$$\prod_{j=0}^{k-2}(1-4^{-(n-s-j)})>
1-\sum_{r=sk+1}^{\infty}4^{-r}=1-\frac1{3\cdot4^{sk}}.$$
Also, $[s]/4^{s-1}\ge5/4$ and $k-1\ge2$. Therefore
$$\frac{|\m B_4(n,k,s)|}{4^{E_B}}>
\frac54\cdot\frac1{(1-4^{-1})(1-4^{-2})}
\left(1-\frac1{3\cdot4^6}\right)>\frac32.$$
\end{proof}

We now prove the main result. We may assume that $\ff$ is inclusion-maximal, i.e. if we add any new member to $\ff$, then it will lose its property $\nu(\ff)\le s$. Note that if $\ff$ is inclusion-maximal, then $\nu(\ff)=s$.

If $\ff$ is isomorphic to a subfamily of $\m A_4(k,s)$ or $\m B_4(n,k,s)$, then the bound and the equality conditions follow from Lemma \ref{lemma:comparison-a-b}. Thus we assume that $\ff$ is not contained in any copy of either family and prove a strict inequality.

We once again decompose $\ff$ as in Section \ref{sec:decomposition}.
$$\ff = \ff[\m K] \cup \m R = \ff[\m C_1]\cup \m R \cup \bigcup_{i=2}^{k-1} \ff[\m W_i].$$
Here $$\m K = \{G \in \gr{k-1}n : \ff[G] = \gr kn[G]\},$$ the remainder is defined as $\m R = \ff\setminus\ff[\m K]$, and $\m C_1, \m W_2, \m W_3, \ldots, \m W_{k-1}$ come from the peeling procedure for $\m K$. Let $S$ be an $s$-dimensional subspace containing the span of all lines in $\m C_1$.

Lemma \ref{lemma:upper-layer} gives
\begin{equation}\label{eq:r-for-four}
|\m R|\le\left(\frac{16}{33}+\frac{k+1/4}{3^k}\right)4^{E_A}
\le\left(\frac{16}{33}+\frac{13}{108}\right)4^{E_A}
<\frac23 4^{E_A},
\end{equation}
where we used that $(k+1/4)/3^k$ decreases for $k\ge3$. By Lemma \ref{lemma:lower-layers-small},
\begin{equation}\label{eq:layers-for-four}
\sum_{i=2}^{k-1}|\ff[\m W_i]|\le\frac{16}{99}4^{\max\{E_A, E_B\}-|n-N|}
<\frac16 4^{\max\{E_A, E_B\}-|n-N|}.
\end{equation}

We distinguish three cases based on the value of $n$.

\medskip\noindent\textbf{Case I. $n<N$.}\par\nopagebreak[4]
\noindent Here $E_B\le E_A-2$. By Claim \ref{claim:B-size},
$$|\ff[\m C_1]|\le|\m B_4(n,k,s)|\le\frac{64}{33}4^{E_B}
\le\frac4{33}4^{E_A}<\frac18 4^{E_A}.$$
Combining this with \eqref{eq:r-for-four} and \eqref{eq:layers-for-four}, we obtain
$$|\ff|<\left(\frac23+\frac1{24}+\frac18\right)4^{E_A}
=\frac56 4^{E_A}<4^{E_A}\le|\m A_4(k,s)|.$$

\medskip\noindent\textbf{Case II. $n=N$.}\par\nopagebreak[4]
\noindent Now put $E=E_A=E_B$. Since $\ff$ is not contained in any copy of $\m B_4(n,k,s)$,  it has a member disjoint from any $s$-dimensional subspace that contains the span of lines in $\m C_1$. We may assume that this span is $s$-dimensional (if it is smaller, we add arbitrary lines). Lemma \ref{lemma:stability-b} gives
$$|\ff[\m C_1]|<\frac{16}{33}4^E<\frac12 4^E.$$
Thus, by Claim \ref{claim:B-size-four},
$$|\ff|<\left(\frac23+\frac16+\frac12\right)4^E
=\frac43 4^E<\frac32 4^E<|\m B_4(n,k,s)|.$$

\medskip\noindent\textbf{Case III. $n>N$.}\par\nopagebreak[4]
\noindent Here $E_A\le E_B-2$. As in Case II, Lemma \ref{lemma:stability-b}, applied as in Case II, gives $|\ff[\m C_1]|<\frac12 4^{E_B}$. Together with \eqref{eq:r-for-four} and \eqref{eq:layers-for-four}, these bounds give
$$|\ff|<\left(\frac1{24}+\frac1{24}+\frac12\right)4^{E_B}
=\frac7{12}4^{E_B}<4^{E_B}\le|\m B_4(n,k,s)|.$$

This proves the bound and all the equality conditions for $q=4$.
\end{proof}

\subsection{Field of order three}\label{sec:ord3}
\begin{proof}[Proof of Theorem \ref{thm:main} for $q=3$]
We start by providing stronger lower bounds for the sizes of the two largest families.

\begin{claim}\label{claim:AB-size-three}
For $k\ge3$ and $s\ge2$, we have
$$|\m A_3(k,s)|>\frac53 3^{E_A}.$$
If $n\ge N$, then  
$$|\m B_3(n,k,s)|>
\begin{cases}
\dfrac94 3^{E_B},&k\ge4,\ s\ge2,\\[4pt]
\dfrac{12}5 3^{E_B},&k=3,\ s\ge3.
\end{cases}$$
\end{claim}
\begin{proof}
By the product formula for Gaussian coefficients and $sk\ge6$, we have
\begin{align*}
\frac{|\m A_3(k,s)|}{3^{E_A}}
&= 3^{-sk^2+k}\cdot\prod_{i=1}^k\frac{3^{sk-1+i} - 1}{3^i-1}= \frac{\prod_{j=0}^{k-1}(1-3^{-(sk+j)})}{\prod_{i=1}^k(1-3^{-i})} >\\
&>\frac{1-\sum_{r=sk}^{\infty}3^{-r}}{(1-3^{-1})(1-3^{-2})(1-3^{-3})}\ge \\
&\ge\frac{729}{416}\left(1-\frac1{486}\right)=\frac{1455}{832}>\frac53.
\end{align*}

As in the proof of Claim \ref{claim:B-size-four}, Claim \ref{claim:B-size} gives
$$\frac{|\m B_3(n,k,s)|}{3^{E_B}}>
\frac{[s]}{3^{s-1}}\cdot
\frac{1-1/(2\cdot3^{sk})}{\prod_{i=1}^{k-1}(1-3^{-i})}.$$
If $k\ge4$, then $[s]/3^{s-1}\ge4/3$ and $sk\ge8$, hence
$$\frac{|\m B_3(n,k,s)|}{3^{E_B}}>
\frac43\cdot\frac{729}{416}\left(1-\frac1{2\cdot3^8}\right)>\frac94.$$
If $k=3$ and $s\ge3$, then $[s]/3^{s-1}\ge13/9$ and $sk\ge9$, hence
$$\frac{|\m B_3(n,k,s)|}{3^{E_B}}>
\frac{13}9\cdot\frac{27}{16}\left(1-\frac1{2\cdot3^9}\right)>\frac{12}5.$$
\end{proof}

We now prove the main result. We may assume that $\ff$ is inclusion-maximal, i.e. if we add any new member to $\ff$, then it will lose its property $\nu(\ff)\le s$. Note that if $\ff$ is inclusion-maximal, then $\nu(\ff)=s$.

If $\ff$ is isomorphic to a subfamily of $\m A_3(k,s)$ or $\m B_3(n,k,s)$, then the bound and the equality conditions follow from Lemma \ref{lemma:comparison-a-b}. Thus we assume that $\ff$ is not contained in any copy of either family and prove a strict inequality.

We once again decompose $\ff$ as in Section \ref{sec:decomposition}.
$$\ff = \ff[\m K] \cup \m R = \ff[\m C_1]\cup \m R \cup \bigcup_{i=2}^{k-1} \ff[\m W_i].$$
Here $$\m K = \{G \in \gr{k-1}n : \ff[G] = \gr kn[G]\},$$ the remainder is defined as $\m R = \ff\setminus\ff[\m K]$, and $\m C_1, \m W_2, \m W_3, \ldots, \m W_{k-1}$ come from the peeling procedure for $\m K$. Let $S$ be an $s$-dimensional subspace containing the span of all lines in $\m C_1$.

Lemma \ref{lemma:upper-layer} gives
$$|\m R|\le\left(\frac9{10}+\frac{k+1/3}{2^k}\right)3^{E_A}.$$
Since $(k+1/3)/2^k$ decreases for $k\ge3$, we obtain
\begin{equation}\label{eq:r-for-three}
|\m R|\le\frac{79}{60}3^{E_A}\quad(k\ge3),
\qquad |\m R|\le\frac{281}{240}3^{E_A}\quad(k\ge4).
\end{equation}

By Lemma \ref{lemma:lower-layers-small},
$$\sum_{i=2}^{k-1}|\ff[\m W_i]|\le\frac95 3^{\max\{E_A, E_B\}-|n-N|}S_k(3,s).$$
By \eqref{eq:Sdecay}, $S_3(3,s)=3^{2-s}/4$ and
$$S_4(3,s)=\frac{45}{8}3^{-2s}\le\frac5{72},\qquad
S_{k+1}(3,s)\le\frac5{18}S_k(3,s).$$
Therefore $\sum_{i=2}^{k-1}|\ff[\m W_i]|\le\frac9{20}3^{\max\{E_A, E_B\}-|n-N|}$ for all $k\ge3$ and $s\ge2$. Moreover,
\begin{equation}\label{eq:layers-for-three}
\sum_{i=2}^{k-1}|\ff[\m W_i]|\le
\begin{cases}
\dfrac18 3^{\max\{E_A, E_B\}-|n-N|},&k\ge4,\ s\ge2,\\[4pt]
\dfrac3{20}3^{\max\{E_A, E_B\}-|n-N|},&k=3,\ s\ge3.
\end{cases}
\end{equation}

We distinguish three cases based on the value of $n$.

\medskip\noindent\textbf{Case I. $n<N$.}\par\nopagebreak[4]
\noindent Here $E_B\le E_A-(k-1)$. By Claim \ref{claim:B-size},
$$|\ff[\m C_1]|\le|\m B_3(n,k,s)|\le\frac{27}{10}3^{E_B}.$$
If $k\ge4$, then $E_B\le E_A-3$. Combining this with \eqref{eq:r-for-three}, \eqref{eq:layers-for-three} and Claim \ref{claim:AB-size-three}, we obtain
$$|\ff|\le\left(\frac{281}{240}+\frac1{24}+\frac1{10}\right)3^{E_A}
=\frac{21}{16}3^{E_A}<\frac53 3^{E_A}<|\m A_3(k,s)|.$$
If $k=3$ and $s\ge3$, then $E_B\le E_A-2$, and the same bounds give
$$|\ff|\le\left(\frac{79}{60}+\frac1{20}+\frac3{10}\right)3^{E_A}
=\frac53 3^{E_A}<|\m A_3(k,s)|.$$
If $k=3$ and $s=2$, then $9\le n<N=10$, so $n=9=(s+1)k$. In this case the bound and the equality conditions follow from \cite[Theorem 1.3]{feng2026erdhosmatchingconjecturevector}.

\medskip\noindent\textbf{Case II. $n=N$.}\par\nopagebreak[4]
\noindent Now put $E=E_A=E_B$. Since $\ff$ is not contained in any copy of $\m B_3(n,k,s)$, it has a member disjoint from $S$. Lemma \ref{lemma:stability-b} gives
$$|\ff[\m C_1]|<\frac9{10}3^E.$$
If $k\ge4$, then \eqref{eq:r-for-three}, \eqref{eq:layers-for-three} and Claim \ref{claim:AB-size-three} give
$$|\ff|<\left(\frac{281}{240}+\frac18+\frac9{10}\right)3^E
=\frac{527}{240}3^E<\frac94 3^E<|\m B_3(n,k,s)|.$$
If $k=3$ and $s\ge3$, the same bounds give
$$|\ff|<\left(\frac{79}{60}+\frac3{20}+\frac9{10}\right)3^E
=\frac{71}{30}3^E<\frac{12}5 3^E<|\m B_3(n,k,s)|.$$

It remains to consider $k=3$, $s=2$ and $n=10$. Here $E=15$. We use the same estimates as in the proof of Lemma \ref{lemma:upper-layer}, retaining the bound $[a]$ for the number of extensions of a two-dimensional subspace.

If $\m R\ne\varnothing$, choose $G$ as in that proof and put $a=\dim A_G-2\le6$ and $d=a-3$. By the choice of $G$, every two-dimensional subspace is contained in at most $[a]$ members of $\m R$. Lemma \ref{lemma:extensions} gives
$$|\m R[X]|\le[6]^{2-\dim X}[a]\qquad(\dim X\le2).$$
If $a\le3$, then
$$|\m R|\le[6]^2[3]=1\,722\,448.$$
If $a=6$, then $d=3$ and Lemma \ref{lemma:stability-a}, together with \eqref{eq:r2'} and \eqref{eq:r2''}, gives
$$|\m R|\le\left(\frac1{10}+\frac1{24}+\frac38\right)3^{15}
=\frac{31}{60}3^{15}<14\,366\,024.$$

Now assume $a\in\{4,5\}$. We partition $\m R$ into $\m R_1$, $\m R_2'$ and $\m R_2''$ as in the proof of Lemma \ref{lemma:upper-layer}. The estimate for $\m R_1$ gives
\begin{align*}
|\m R_1|&\le\gauss{a+2}{d}[6]^{2-d}[a]\\
&\le\max\left\{[6]^2[4],\gauss72[5]\right\}
=12\,035\,023.
\end{align*}
Every member of $\m R_2'$ meets the two-dimensional subspace $G$ in at least a line. Thus
$$|\m R_2'|\le[2][6][a]\le[2][6][5]=176\,176.$$
For $\m R_2''$, apply the same peeling procedure to its projection modulo $G$. In \eqref{eq:r2''}, use $|\m R[W]|\le[6]^{2-i}[a]$ for $i=1,2$ and $|\m R[W]|\le1$ for $i=3$. Since $s-1=1$, the resulting families satisfy $|\m W_i|\le[i]^i$. We obtain
\begin{align*}
|\m R_2''|&\le3^2[6][a]+3^4[2]^2[a]+3^6[3]^3\le \\
&\le3^2[6][5]+3^4[2]^2[5]+3^6[3]^3
=2\,154\,825.
\end{align*}
Combining these bounds, and including the case $\m R=\varnothing$, we have
$$|\m R|\le12\,035\,023+176\,176+2\,154\,825=14\,366\,024.$$

For the lower layers, Lemma \ref{lemma:lower-layers} gives
$$|\ff[\m W_2]|\le J(10,3,2)=[4]^2[8]=5\,248\,000.$$
For $\ff[\m C_1]$, use the estimate in the proof of Lemma \ref{lemma:stability-b} before applying the bounds for Gaussian coefficients:
$$|\ff[\m C_1]|\le[1]\gauss92+([2]-[1])[6]\gauss81
=11\,651\,380.$$
Therefore
\begin{align*}
|\ff|&\le14\,366\,024+5\,248\,000+11\,651\,380\le \\
&=31\,265\,404<32\,268\,640
=\gauss{10}3-3^6\gauss83=|\m B_3(10,3,2)|.
\end{align*}

\medskip\noindent\textbf{Case III. $n>N$.}\par\nopagebreak[4]
\noindent Here $E_A\le E_B-2$. Since $\ff$ is not contained in any copy of $\m B_3(n,k,s)$, Lemma \ref{lemma:stability-b} provides a bound on $\ff[\m C_1]$. Together with \eqref{eq:r-for-three} and the general bound for the lower layers, these bounds give
$$|\ff|<\left(\frac{79}{540}+\frac3{20}+\frac9{10}\right)3^{E_B}
=\frac{323}{270}3^{E_B}<\frac43 3^{E_B}.$$
On the other hand, by Claim \ref{claim:B-size} and Lemma \ref{lemma:gauss},
$$|\m B_3(n,k,s)|\ge[s]3^{(k-1)(s-1)}\gauss{n-s}{k-1}
\ge\frac{[s]}{3^{s-1}}3^{E_B}\ge\frac43 3^{E_B}.$$
Thus $|\ff|<|\m B_3(n,k,s)|$.

This proves the bound and all the equality conditions for $q=3$.
\end{proof}

\section{Binary field}\label{sec:ord2}
This section is dedicated to the proof of the main theorem for the remaining case $s \ge 2, k \ge 3, n \ge (s+1)k$ and $q=2$. For $n > N = sk+s+k-1$ the proof does not need any further combinatorial ideas but those presented in the previous sections. However some sharper bounds are needed, as in the cases $q=3, q=4$.  For $n \le N$ the proof is more delicate. It generally follows the structure of the proof for $q \ge 5$, but we need to prove stronger counterparts of the previous lemmas. Note that if $s = 2$, then $n \le sk + s + k -1$ means $n \le 3k+1$. However the case $n = 3k$ was settled previously in \cite[Theorem 1.3]{feng2026erdhosmatchingconjecturevector}. The remaining case $s=2, n=3k+1$ needs more quantitative bounds and is treated separately from the case $s \ge 3$.

Throughout the section we have $s \ge 2, k \ge 3$ and $n \ge (s+1)k$ if it is not specified.

First we prove a bound on Gaussian coefficients. Put $P_j = \prod_{r=1}^j(1-2^{-r})^{-1}$.

\begin{lemma}\label{lemma:gauss-2}
    Let $a \ge b \ge 0, a \ge 1$ and $j \ge 0$ be integers. Then we have $$2^{b(a-b)} \le \gauss{a}{b}_2 \le P_b2^{b(a-b)}; \qquad P_j \le 7/2.$$ 
\end{lemma}

\begin{proof}
    The lower bound on the Gaussian coefficient follows from Lemma \ref{lemma:gauss}. To see the upper bound, consider the following series of inequalities: $$\gauss ab_2 = \prod_{j=1}^b \frac{2^{a-b+j}-1}{2^j-1} = \prod_{j=1}^b 2^{a-b}\cdot\frac{1-2^{-(a-b+j)}}{1 - 2^{-j}} \le 2^{b(a-b)} \cdot \prod_{j=1}^b(1-2^{-j})^{-1}= P_b 2^{b(a-b)}.$$

    To see the bound on $P_j$, note that we have $$\prod_{r = 1}^j(1-2^{-r}) \ge \prod_{r \ge 1}(1-2^{-r}) \ge (1/2)\cdot(3/4)\cdot(7/8)\cdot\left(1 - \sum_{r\ge 4}2^{-r}\right) = 147/512 > 2/7.$$
\end{proof}

\subsection{Analysis of the largest families}

First we prove sharper lower bounds on the sizes of the largest examples.

\begin{claim}\label{claim:A-size-2}
    Let $k, s \ge 2$ and $n \ge (s+1)k$. Then the first construction satisfies $$|\mathcal A_2(k,s)|>P_k(1-2^{1-sk})2^{E_A}.$$ In particular, for $k,s\ge3$, $$|\mathcal A_2(k,s)|>3\cdot2^{E_A}.$$
\end{claim}

\begin{proof}
    The exact size of the first construction is proved in Claim \ref{claim:A-size} and the product formula for Gaussian coefficients gives $$|\mathcal A_2(k,s)| = \gauss{(s+1)k-1}{k} =P_k2^{E_A}\prod_{j=0}^{k-1}(1-2^{-(sk+j)}).$$
    
    The numerator product is larger than $1-\sum_{r\ge sk}2^{-r}=1-2^{1-sk}$, proving the first inequality. When $s,k\ge3$, we have $$P_k(1-2^{1-sk})\ge P_3(1-2^{-8})=85/28>3,$$ proving the second statement.
    
\end{proof}

\begin{claim}\label{claim:B-size-2}
     Let $k, s \ge 2$ and $n \ge N$. Then the second construction satisfies $$|\mathcal B_2(n,k,s)|> 2(1-2^{-s})P_{k-1}(1-2^{s+k-n-1})2^{E_B}.$$
\end{claim}

\begin{proof}
    Claim~\ref{claim:B-size} together with the product formula for Gaussian coefficients gives $$ \frac{|\mathcal B_2(n,k,s)|}{2^{E_B}} \ge2(1-2^{-s})P_{k-1}\prod_{j=0}^{k-2}(1-2^{-(n-s-j)}).$$
    
    The smallest numerator exponent is $n-s-k+2$. Thus the product is larger than $1-2^{s+k-n-1}$, which proves the claim.
\end{proof}

\begin{lemma}\label{lemma:comparison-a-b-2}
    Let $s\ge 2, k\ge 2$ be positive integers and $n \ge (s+1)k$. Then we have \begin{enumerate}
        \item if $n < N$, then $|\m A_2(k,s)| > |\m B_2(n, k,s)|$
        \item if $n \ge N$, then $|\m B_2(n, k,s)| > |\m A_2(k,s)|$
    \end{enumerate}
\end{lemma}

\begin{proof}
For the first assertion, $sk-1>k$, so Claim~\ref{claim:A-size-2} gives $$|\mathcal A_2(k,s)|> P_{k-1}\frac{1-2^{1-sk}}{1-2^{-k}}2^{E_A}>P_{k-1}2^{E_A}.$$  Claim \ref{claim:B-size} together with the bounds from Lemmas \ref{lemma:gauss} and \ref{lemma:gauss-2} gives $$|\mathcal B_2(n,k,s)|\le[s]\gauss{n-1}{k-1} <2\cdot2^{s-1}P_{k-1}2^{(n-k)(k-1)} = P_{k-1}2^{E_B +1}\le P_{k-1}2^{E_A-k+2},$$ which completes the comparison.

At $n=N$, the computation as in Lemma~\ref{lemma:comparison-a-b} gives $$ \frac{|\mathcal A_2(k,s)|}{|\mathcal B_2(N,k,s)|} \le\frac{[sk]}{[s][k]2^{(s-1)(k-1)}}<1, $$ because
$[s][k]2^{(s-1)(k-1)} =2^{sk+1}(1-2^{-s})(1-2^{-k})\ge(9/8)2^{sk}>[sk]$. Increasing $n$ increases $|\mathcal B_2(n,k,s)|$, hence the case $n \ge N$ also follows.
\end{proof}

\subsection{Stability of the largest examples}

We need a more accurate stability lemma for $\m B_2(n,k,s)$.

\begin{lemma}\label{lemma:stability-2}
Let $\mathcal F\subset\gr kn$ be inclusion-maximal with
$\nu(\mathcal F)\le s$. If $\mathcal F$ is not contained in any copy of $\mathcal B_2(n,k,s)$, then for any $s$-dimensional $S \subset \mathbb{F}_q^n$ and $$\ff' = \ff'_S = \{F \in \ff: \dim (F\cap S) \ge 1\}$$ we have 
\begin{equation}\label{eq:binline-small}
 \begin{split}
 |\ff'|/2^{\max\{E_A, E_B\}}&\le
 \begin{cases}1,&n<N,\\P_{k-1}(1-2^{2-s-k}),&n=N, \\P_{k-1}(1-2^{-s}),&n>N\end{cases}
 \end{split}
\end{equation}
\end{lemma}

\begin{proof}
By analogy with Lemma \ref{lemma:stability-b}, we get the following bound.
$$|\ff'| \le [s-1]\cdot\gauss{n-1}{k-1} + ([s]-[s-1])[sk]\cdot\gauss{n-2}{k-2}.$$

Applying the estimates from Lemma \ref{lemma:gauss-2}, we get
\begin{align*}
 |\ff'| &\le (1-2^{1-s})P_{k-1}2^{(n-k)(k-1)+s-1} + 2^{s-1}2^{sk}P_{k-2}2^{(n-k)(k-2)} = \\&= \left((1-2^{1-s})P_{k-1} + 2^{sk+k-n}P_{k-2}\right)2^{E_B}
\end{align*}

For $n < N$ we use $\gauss ab \le P_b2^{b(a-b)} \le 2^{b(a-b+1)}$ to get \begin{align*}|\ff'| &\le [s-1]\cdot2^{(n-k+1)(k-1)} + 2^{s-1}\cdot 2^{sk}\cdot 2^{(n-k+1)(k-2)} \le \\&\le [s-1]2^{(N-k)(k-1)} + 2^{sk+s-1}2^{(N-k)(k-2)} \le \\& \le ([s-1]+1)2^{(N-k)(k-1)} = 2^{(N-k)(k-1)+s-1} = 2^{E_A}.\end{align*}

For $n=N$, use $P_{k-2}=P_{k-1}(1-2^{1-k})$ and we get $$|\ff'|/2^{\max\{E_A, E_B\}} = |\ff'|/2^{E_B}\le (1-2^{1-s})P_{k-1} + 2^{1-s}(1-2^{1-k})P_{k-1} = P_{k-1}(1-2^{2-s-k}).$$

For $n>N$, use $2^{(s+1)k-n}\le2^{-s}$ and $P_{k-2}\le P_{k-1}$. We get $$|\ff'|/2^{\max\{E_A, E_B\}} = |\ff'|/2^{E_B} \le (1-2^{1-s})P_{k-1} + 2^{-s}P_{k-1} = P_{k-1}(1-2^{-s}).$$

\end{proof}

\subsection{The upper layer of the approximation}

We follow the same decomposition as in the main part of the paper.
We assume that $\ff$ is inclusion-maximal. For an inclusion-maximal family $\mathcal F$ with $\nu(\mathcal F)\le s$, let $\mathcal K$, $\mathcal R$, $\mathcal C_1$ and $\mathcal W_i$ be the families from Section~\ref{sec:decomposition}. Thus
\begin{equation}\label{eq:bindecomposition} \mathcal F=\mathcal F[\mathcal C_1]\cup\mathcal R \cup\bigcup_{i=2}^{k-1}\mathcal F[\mathcal W_i].\end{equation} A nonzero subspace $X$ with $\dim X<k$ is a \textit{full core} if $\mathcal F[X]=\gr kn[X]$. Such a core exists if and only if $\mathcal K\ne\varnothing$: every $(k-1)$-space containing a full core is itself full.

This section is dedicated to bounding $\m R$. The main novelty in comparison to the case $q \ge 5$ is as follows: if $\m K$ is not empty, we provide a stronger bound on $\m R$, and if $\m K$ is empty then $\ff = \m R$ and we only need to compare the size of the remainder (which is the size of the family) to $|\m A_2(k,s)|$ and $|\m B_2(n,k,s)|$. To prove a better bound when $\m K \neq \varnothing$, that is a full core exists, we  bound separately the number of subspaces that intersect this full core and that avoid it. Another novelty is that to obtain better bounds on different parts of the decomposition sometimes we decompose these parts or their projections once again thereby the decomposition becomes recursive.

We now pass to bounding the size of the remainder. Assume that $\ff$ is not contained in a copy of $\m A_2(k,s)$ and that $\m R$ is not empty. Choose a $(k-1)$-space $G$ contained in a member of $\mathcal R$
so that $\dim A_G$ is largest, and put $d=\dim A_G-sk+1\le k$ as in Lemma \ref{lemma:upper-layer}. By the same argument as in Lemma \ref{lemma:upper-layer}, we have $d \le k$. Also decompose the remainder into $$\m R_1 = \{F\in\mathcal R:\dim(F\cap A_G)\ge d\}; \qquad \m R_2 = \m R \setminus \m R_1.$$  

First we prove that either $\m R_1$ is small or the whole $\m R$ can be bounded. 

\begin{lemma}\label{lemma:bincounting}
If $d\le0$, then $|\mathcal R|\le2^{E_A}$. If $d>0$, then
\begin{equation}\label{eq:binfirstpart}
 \frac{|\mathcal R_1|}{2^{E_A}}\le
 \begin{cases}P_d,&d<k,\\8\cdot2^{-k},&d=k.\end{cases}
\end{equation}
\end{lemma}

\begin{proof}
By the choice of $G$ and Lemma~\ref{lemma:codim}, every $(k-1)$-space is contained in at most $[sk-k+d]$ members of $\mathcal R$.
Consequently, Lemma~\ref{lemma:extensions} gives
\begin{equation}\label{eq:bincountdegrees}
 |\mathcal R[X]|\le[sk]^{k-1-\dim X}[sk-k+d]
 \qquad(\dim X\le k-1).
\end{equation}
If $d\le0$, this yields $|\mathcal R|\le[sk]^{k-1}[sk-k]\le2^{E_A}$.

For $0<d<k$, each member of $\mathcal R_1$ contains a $d$-space of $A_G$. Hence
\begin{equation}\label{eq:binfirst-raw}
 \begin{split}
 |\mathcal R_1|
 &\le\gauss{sk+d-1}{d}[sk]^{k-d-1}[sk-k+d]\le \\
 &\le P_d2^{d(sk-1)+sk(k-d-1)+sk-k+d}=P_d2^{E_A}.
 \end{split}
\end{equation}

For $d=k$, we use the argument of Lemma~\ref{lemma:stability-a}, retaining the binary estimates.
Choose $U\in\ff$ outside $A_G$ and a $(k-1)$-space $T\subset A_G$ containing $U\cap A_G$.
At most $[k-1]\gauss{sk+k-2}{k-1}$ members of $\mathcal R_1$ meet $T$.
The images modulo $T$ of the remaining members have matching number at most $s-1$.
Indeed, an $s$-matching of images lifts to an $s$-matching in $A_G$ whose span is disjoint from $T$, hence also from $U$.
Together with $U$ this would give an $(s+1)$-matching in $\ff$.
The quotient $A_G/T$ has dimension $sk$, so \cite[Theorem 1.3]{feng2026erdhosmatchingconjecturevector} bounds the number of images by $\gauss{sk-1}{k}$.
Each image has $2^{k(k-1)}$ lifts disjoint from $T$. Thus
\begin{equation}\label{eq:binfirst-full-raw}
 |\mathcal R_1|\le[k-1]\gauss{sk+k-2}{k-1}
                    +2^{k(k-1)}\gauss{sk-1}{k}.
\end{equation}
By Lemma~\ref{lemma:gauss-2},
\[
 \frac{|\mathcal R_1|}{2^{E_A}}
 \le P_{k-1}2^{-(s-1)k}+P_k2^{-k}
 \le7\cdot2^{-k}<8\cdot2^{-k}.
\]
\end{proof}
Now we analyze $\m R_2$ to bound its size. We decompose it into two families: subspaces that intersect $G$ and that avoid $G$. $$\m R_2'=\{F \in \m R_2: \dim(F\cap G) \ge 1\}; \qquad \m R_2'' = \{F \in \m R_2: F \cap G = \{\vec 0 \}\}.$$ Consider a projection $\pi: \mathbb{F}_q^n \to \mathbb{F}_q^n/G$ and a family $\m P = \{\pi(R): R \in \m R_2''\}$. 

\begin{claim}
    For $\mathcal P$ we have $\nu(\mathcal P)\le s-1$.
\end{claim}

\begin{proof}
    The proof is similar to the proof of Claim \ref{claim:nu_P_s-1}.
\end{proof}

Apply the peeling procedure from Section~\ref{subsec:spread} to $\mathcal P$ with parameter $s-1$.
Denote its outputs by $\widehat{\mathcal W}_1,\ldots,\widehat{\mathcal W}_k$, to distinguish them from the families in \eqref{eq:bindecomposition}.
By Lemma~\ref{lemma:peeling},
\[
 \mathcal P=\bigcup_{i=1}^k\mathcal P[\widehat{\mathcal W}_i],
 \qquad |\widehat{\mathcal W}_i|\le[(s-1)i]^i.
\]
In particular, $\widehat{\mathcal W}_k\subset\mathcal P$ consists of the $k$-spaces remaining after all replacements at the first stage, $i=k$. We first bound the sizes of $\m R_2$ and $\m R$ with respect to the size of $\widehat{\mathcal W}_k$, then we bound the size of $\widehat{\mathcal W}_k$.

\begin{lemma}\label{lemma:binsecond}
If $d>0$, then
\begin{equation}\label{eq:binsecond}
 \begin{split}
 \frac{|\mathcal R_2|}{2^{E_A}}
 &\le\frac{|\widehat{\mathcal W}_k|}{2^{(s-1)k^2}}
                  +2^{d-(s-1)(k-1)},\\
 \frac{|\mathcal R|}{2^{E_A}}
 &\le P_{k-1}+\frac{|\widehat{\mathcal W}_k|}{2^{(s-1)k^2}}
                  +2^{-(s-2)(k-1)}.
 \end{split}
\end{equation}
For $s=2$, $k=3$, we also have $|\mathcal R|\le\frac{15}{4}2^{15}$.
\end{lemma}

\begin{proof}
By \eqref{eq:bincountdegrees}, the members meeting $G$ contribute at most
$[k-1][sk]^{k-2}[sk-k+d]$.
Each $i$-space in the quotient has $2^{(k-1)i}$ lifts disjoint from $G$.
Every member of $\mathcal R_2''$ whose image contains a member of $\widehat{\mathcal W}_i$ contains one of its lifts.
For $i<k$ use \eqref{eq:bincountdegrees}; for $i=k$ each lift contributes at most one member. This gives
\begin{align}
 |\mathcal R_2|
 &\le[k-1][sk]^{k-2}[sk-k+d]\notag +\\
 &\quad+\sum_{i=1}^{k-1}[(s-1)i]^i2^{(k-1)i}[sk]^{k-1-i}[sk-k+d]
       +2^{k(k-1)}|\widehat{\mathcal W}_k|.\label{eq:binsecond-raw}
\end{align}
After division by $2^{E_A}$, the terms preceding the last one sum to at most
\[
 2^{d-k}\left(
 \sum_{i=1}^{k-1}2^{-(s-2)i(k-i)-(i-1)(k-i)}
 +2^{-(s-2)k-1}\right)
 \le2^{d-(s-1)(k-1)}.
\]
Indeed, $i(k-i)\ge k-1$, and
\[
 \sum_{i=1}^{k-1}2^{-(i-1)(k-i)}
 \le1+(k-2)2^{2-k}\le\frac32,
 \qquad 2^{-(s-2)k-1}\le\frac12\,2^{-(s-2)(k-1)}.
\]
This proves the first inequality in \eqref{eq:binsecond}.
For the second, if $d<k$, add $|\mathcal R_1|\le P_{k-1}2^{E_A}$ and use $d\le k-1$.
If $d=k$, use
$8\cdot2^{-k}+2^{-(s-2)(k-1)}\le2<P_{k-1}$ instead.
Since $|\widehat{\mathcal W}_k|\le[(s-1)k]^k<2^{(s-1)k^2}$, we also obtain
\begin{equation}\label{eq:bincountglobal}
 |\mathcal R|\le\left(P_{k-1}+1+2^{-(s-2)(k-1)}\right)2^{E_A}.
\end{equation}
The same inequality holds for $d\le0$ by Lemma~\ref{lemma:bincounting}.

For $s=2$, $k=3$, use $|\widehat{\mathcal W}_3|\le[3]^3=343$ in \eqref{eq:binsecond-raw}.
The bounds for $\mathcal R_1$ in \eqref{eq:binfirst-raw} and \eqref{eq:binfirst-full-raw}, together with the bound for $d\le0$, give respectively
\[
 \begin{array}{c|rrrr}
 d&d\le0&1&2&3\\ \hline
 |\mathcal R|\text{ is at most}&27\,783&90\,262&122\,764&76\,728.
 \end{array}
\]
All four numbers are smaller than $(15/4)2^{15}=122\,880$.
\end{proof}

When a full core exists, we can project modulo this core instead of $G$.
Let $H$ be a full core of dimension $1\le t<k$, let $\pi_H$ be the quotient map modulo $H$, and put
\[
 \mathcal P_H=\{\pi_H(F):F\in\ff,\ F\cap H=0\}.
\]
We have $\nu(\mathcal P_H)\le s-1$.
Indeed, an $s$-matching of images would lift to an $sk$-dimensional span disjoint from $H$.
Since $n\ge(s+1)k$, we could extend $H$ to a $k$-space disjoint from that span.
This extension belongs to $\ff$ because $H$ is a full core, giving an $(s+1)$-matching in $\ff$, a contradiction.

Apply the peeling procedure to $\mathcal P_H$ with parameter $s-1$, and denote its outputs by $\widehat{\mathcal W}_i^H$.
Then
\[
 \mathcal P_H=\bigcup_{i=1}^k\mathcal P_H[\widehat{\mathcal W}_i^H],
 \qquad |\widehat{\mathcal W}_i^H|\le[(s-1)i]^i.
\]

\begin{lemma}\label{lemma:binprojection}
For a full core $H$ of dimension $1\le t<k$, we have
\begin{equation}\label{eq:binfullR}
 \frac{|\mathcal R|}{2^{E_A}}
 \le\frac{|\widehat{\mathcal W}_k^H|}{2^{(s-1)k^2}}
       +2^{1-(s-2)(k-1)}.
\end{equation}
If $s=2$, then
\begin{equation}\label{eq:binfullscaled}
 \frac{|\mathcal R|}{2^{E_A}}\le\frac52\,2^{t-k+1}.
\end{equation}
\end{lemma}

\begin{proof}
By Lemma~\ref{lemma:extensions}, the members of $\mathcal R$ meeting $H$ contribute at most $[t][sk]^{k-1}$.
Each $i$-space in the quotient has $2^{ti}$ lifts disjoint from $H$, and each lift lies in at most $[sk]^{k-i}$ members of $\mathcal R$.
Consequently,
\begin{equation}\label{eq:binprojection-raw}
 |\mathcal R|\le[t][sk]^{k-1}
 +\sum_{i=1}^{k-1}[(s-1)i]^i2^{ti}[sk]^{k-i}
 +2^{tk}|\widehat{\mathcal W}_k^H|.
\end{equation}
At $t=k-1$, the first term and the summands with $i<k$ are precisely those in \eqref{eq:binsecond-raw} with $d=k$.
The calculation in the proof of Lemma~\ref{lemma:binsecond} bounds their sum by $2^{E_A+1-(s-2)(k-1)}$.
They only decrease when $t$ decreases, while
$2^{tk}|\widehat{\mathcal W}_k^H|\le2^{k(k-1)}|\widehat{\mathcal W}_k^H|$.
This proves \eqref{eq:binfullR}.

Now let $s=2$ and use $|\widehat{\mathcal W}_k^H|\le[k]^k$ in \eqref{eq:binprojection-raw}.
At $t=k-1$, the first term, the $i=1$ term and the last term, divided by $2^{E_A}$, are at most $1/2$, $1/2$ and $1$, respectively.
For $2\le i\le k-1$, the normalized summand is at most
$2^{i^2-(k+1)i+k}\le2^{2-k}$.
Thus the normalized right side is at most
\[
 2+(k-2)2^{2-k}\le\frac52.
\]
For smaller $t$, each term is at most $2^{t-k+1}$ times the corresponding term at $t=k-1$, since
\[
 [t]\le2^{t-k+1}[k-1],\qquad
 2^{ti}\le2^{t-k+1}2^{(k-1)i}\quad(i\ge1).
\]
This proves \eqref{eq:binfullscaled}.
\end{proof}

We now bound the $k$-dimensional output of the peeling procedure. The following lemma applies to both quotient families above, $\m P$ or $\m P_H$, if $H$ is a full core.

\begin{lemma}\label{lemma:binrecorded}
Let $r\ge1$, $k\ge3$, and $n \ge (r+1)k$. For $\mathcal D\subseteq\gr kn$ with $\nu(\mathcal D)\le r$, the $k$-th output $\mathcal W_k$ of the peeling procedure with parameter $r$ satisfies
\begin{equation}\label{eq:binrecorded}
 |\mathcal W_k|\le
 \left(P_k+2^{1-(r-2)(k-1)}\right)2^{rk^2-k}.
\end{equation}
For $r=2$, $k=3$, we also have
$|\mathcal W_k|\le\frac{15}{4}2^{15}$.
\end{lemma}

\begin{proof}
Let $\mathcal C$ be the family at the end of the $i=k$ stage of the peeling procedure,
so $\mathcal W_k=\mathcal C\cap\gr kn$.
The stopping rule implies that for any non-zero subspace $Y \subset \mathbb{F}_q^n$ we have
\begin{equation}\label{eq:binrecorddegrees}
 |\mathcal W_k[Y]|\le[rk]^{k-\dim Y}.
\end{equation}
Indeed, if this failed for a proper subspace $Y$ of a member of
$\mathcal W_k$, the antichain property would give $Y\notin\mathcal C$.
The link $\mathcal C(Y)$ would then be a family of nonzero
subspaces of dimension at most $k-\dim Y$ and size greater than
$[rk]^{k-\dim Y}$. Lemma~\ref{lemma:spreadbound} would supply
a $[rk]$-spread link inside it, with more than one member.
Its preimage would be a nonzero proper subspace through which
another replacement was possible, contradicting the stopping rule.
For $\dim Y=k$, \eqref{eq:binrecorddegrees} is immediate.

We proceed by induction on $r$. For $r=1$, Lemma~\ref{lemma:peeling} gives
$|\mathcal W_k|\le[k]^k<2^{k^2}$, which is smaller than the
right side of \eqref{eq:binrecorded}.
For $r\ge2$, extend $\mathcal W_k$ to an inclusion-maximal family
$\mathcal H$ with $\nu(\mathcal H)\le r$.
If $\mathcal H$ is contained in a copy of $\mathcal A_2(k,r)$,
then $|\mathcal W_k|\le P_k2^{rk^2-k}$.
Assume otherwise and use the decomposition of $\mathcal H$
from Section~\ref{sec:decomposition}.

$$\m H = \m H[\widetilde{\mathcal K}] \cup \widetilde{\m R} = \widetilde{\m R} \cup \bigcup_{i=1}^{k-1} \m H[ \widetilde{\m T}_i]$$

If both $\widetilde{\m R}$ and $\widetilde{\m K}$ are empty, the bounds below follow immediately. If $\widetilde{\m K}$ is not empty, let $G$ be an arbitrary full core, otherwise let $G$ be a $(k-1)$-dimensional subspace of a member of $\widetilde{\m R}$ maximizing $\dim A_G$. If $G$ was a full core, let $\m G$ be the family of subspaces in $\m H$ that avoid $G$ projected modulo $G$. Otherwise, let $\m G$ be the family of projections of elements of $\widetilde{\m R}_2''$ modulo $G$. With any choice of $G$, the family $\m G$ has matching number at most $r-1$ and the ambient dimension is at least $rk$. We run the peeling procedure on this family and obtain families $\widetilde{\m W}_1, \ldots, \widetilde{\m W}_k$. By the inductive assumption, we have 
\[
 |\widetilde{\mathcal W}_k|\le
 \left(P_k+2^{1-(r-3)(k-1)}\right)2^{(r-1)k^2-k},
\]
and therefore
\begin{equation}\label{eq:binrecord-induction}
 \frac{|\widetilde{\mathcal W}_k|}{2^{(r-1)k^2}}
 \le P_k2^{-k}+2^{-(r-2)(k-1)}.
\end{equation}
Now we distinguish two cases.

\medskip
\noindent \textbf{Case I. $\widetilde{\m K} = \varnothing$}.

\noindent In this case $\m H = \widetilde{\m R}$, and $G$ was a $(k-1)$-dimensional subspace of some member of $\widetilde{\m R}$.
In the notation of the proof of
Lemma~\ref{lemma:bincounting}, the case $d\le0$ gives
$|\mathcal H|\le2^{rk^2-k}$. For $d>0$, the second inequality
in \eqref{eq:binsecond} and \eqref{eq:binrecord-induction} give
\[
 \frac{|\mathcal W_k|}{2^{rk^2-k}} \le  \frac{|\m H|}{2^{rk^2-k}} = \frac{|\widetilde{\mathcal R}|}{2^{rk^2-k}}
 \le P_{k-1}+P_k2^{-k}+2^{1-(r-2)(k-1)}
 =P_k+2^{1-(r-2)(k-1)}.
\]
Here we used $P_{k-1}+P_k2^{-k}=P_k$.

\medskip
\noindent \textbf{Case II. $\widetilde{\m K} \neq \varnothing$}.

\noindent In this case $G$ was a full core. Inequalities
\eqref{eq:binfullR} and \eqref{eq:binrecord-induction} give
\[
 \frac{|\widetilde{\mathcal R}|}{2^{rk^2-k}}
 \le P_k2^{-k}+3\cdot2^{-(r-2)(k-1)}.
\]
By Lemma~\ref{lemma:peeling}, the other layers of the decomposition of $\mathcal H$ contain
at most $[rj]^j$ cores of dimension $j$ for each $1\le j<k$.
By \eqref{eq:binrecorddegrees}, the members of $\mathcal W_k$
covered by these layers number at most
\[
 \sum_{j=1}^{k-1} |\m W_k[ \widetilde{\m T}_j]| \le \sum_{j=1}^{k-1}|\widetilde{\m T}_j|[rk]^{k-j} \le \sum_{j=1}^{k-1}[rj]^j[rk]^{k-j}
 \le(k-1)2^{rk^2-r(k-1)}
 \le2^{rk^2-k-(r-2)(k-1)}.
\]
The last inequality is $(k-1)2^{2-k}\le1$.
Consequently,
\[
 \frac{|\mathcal W_k|}{2^{rk^2-k}}
 \le P_k2^{-k}+4\cdot2^{-(r-2)(k-1)}
 \le P_k+2^{1-(r-2)(k-1)},
\]
where the last inequality uses the fact that since $r \ge 2$ we have
$2^{1-(r-2)(k-1)}\le2<P_{k-1}=P_k(1-2^{-k})$.
This completes the induction.

\medskip
For $r=2$, $k=3$, a copy of $\mathcal A_2(3,2)$ has size
at most $P_3 2^{15}<(15/4)2^{15}$.
If $\mathcal H$ is not contained in such a copy and has no
proper full core, Lemma~\ref{lemma:binsecond} gives the bound.
If it has a proper full core, Lemma~\ref{lemma:binprojection}
bounds $|\widetilde{\mathcal R}|$ by $(5/2)2^{15}$.
Its other layers cover at most
\[
 [2][6]^2+[4]^2[6]
 =3\cdot63^2+225\cdot63=26\,082<2^{15}
\]
members of $\mathcal W_k$, by \eqref{eq:binrecorddegrees}.
Thus $|\mathcal W_k|<(7/2)2^{15}<(15/4)2^{15}$.
\end{proof}

We are now ready to combine the estimates on the remainder. First we deal with the case $n > N$.

\begin{lemma}\label{lemma:bin-large-n-remainder}
Let $n > N$ and let $\mathcal F\subset\gr kn$ be inclusion-maximal with $\nu(\mathcal F)\le s$ and not contained in a copy of $\mathcal A_2(k,s)$. Then $|\mathcal R|\le2^{E_B}$.
\end{lemma}

\begin{proof}
    Note that $E_B - E_A = (n-N)(k-1) \ge k-1$. Inequality~\eqref{eq:bincountglobal} gives $$|\m R| \le \left(P_{k-1} + 1 + 2^{-(s-2)(k-1)}\right)2^{E_A}.$$ If $k \ge 4$, it guarantees $$|\m R| \le \left(7/2 + 2 \right)2^{E_B - (k-1)} \le \frac{7/2+2}{8}2^{E_B} < 2^{E_B}.$$
    If $k = 3$ and $s \ge 3$, we have $$|\m R| \le \frac{8/3+1+1/4}{4}2^{E_B} < 2^{E_B}.$$
    Lastly, if $k = 3$ and $s=2$, a special bound in Lemma \ref{lemma:binsecond} guarantees $$|\m R| \le (15/4)\cdot 2^{E_A} \le (15/16)2^{E_B} < 2^{E_B}.$$
\end{proof}

Next we deal with the case $n \le N$. First we consider the case  where the family $\m K$ of the $(k-1)$-dimensional is not empty .

\begin{lemma}\label{lemma:binremainder-bound-nonempty}
Let $s \ge 3, n \le N$ and let $\mathcal F\subset\gr kn$ be inclusion-maximal with $\nu(\mathcal F)\le s$ and not contained in a copy of $\mathcal A_2(k,s)$. If $\m K \neq \varnothing$, then
\[
  |\mathcal R|/2^{E_A}\le
  \begin{cases}
  3/2,&n<N,\\
  P_k2^{-k}+3\cdot2^{-(s-2)(k-1)},&n=N.
  \end{cases}
 \]
\end{lemma}

\begin{proof}
    Since $\m K$ is not empty, choose $G$ to be an arbitrary full core. We consider a spread decomposition of the family of members of $\ff$ that avoid $G$, projected modulo $G$, into $\widetilde{\m W}_i$ for $i=1, \ldots, k$. Using $|\widetilde{\m W}_k| \le [(s-1)k]^k < 2^{(s-1)k^2}$ in inequality \eqref{eq:binfullR} we get $$|\m R|/2^{E_A} \le 1+2^{1-(s-2)(k-1)} \le 3/2.$$ By Lemma \ref{lemma:binrecorded} with $r = s-1$, we obtain $$|\widetilde{\mathcal W}_k|\le\left(P_k+2^{1-(s-3)(k-1)}\right)2^{(s-1)k^2-k} = \left(2^{-k}P_k+2^{-(s-2)(k-1)}\right)2^{(s-1)k^2}.$$ Substituting it in the same inequality \eqref{eq:binfullR} we get $$|\m R|/2^{E_A}\le 2^{-k}P_k + 2^{-(s-2)(k-1)}+2^{1-(s-2)(k-1)} =  2^{-k}P_k + 3\cdot 2^{-(s-2)(k-1)}.$$
\end{proof}

Lastly we consider $n \le N$ and $\m K$ might be empty.

\begin{lemma}\label{lemma:binremainder}
Let $n \le  N$ and let $\mathcal F\subset\gr kn$ be inclusion-maximal with $\nu(\mathcal F)\le s$ and not contained in a copy of $\mathcal A_2(k,s)$. Then  \[
  |\mathcal R|<
  \begin{cases}|\mathcal A_2(k,s)|,&n<N,\\
              |\mathcal B_2(N,k,s)|,&n=N.\end{cases}
 \]
\end{lemma}

\begin{proof}

\medskip
\noindent\textbf{Case I. $n = N$}

\noindent If $ s\ge 3$, inequality~\eqref{eq:bincountglobal} and Claim~\ref{claim:B-size-2} give
\[
 \frac{|\mathcal R|}{2^{E_A}}
 \le P_{k-1}+\frac54
 <\frac74P_{k-1}(1-2^{-9})\le 2\left(1 - 2^{-s}\right)P_{k-1}(1-2^{-sk})
 <\frac{|\mathcal B_2(N,k,s)|}{2^{E_A}}.
\]

If $s=2$, $k=3$, Lemma~\ref{lemma:binsecond} and Claim~\ref{claim:B-size-2} give
\[
 \frac{|\mathcal R|}{2^{15}}\le\frac{15}{4}
 <\frac{63}{16}<\frac{|\mathcal B_2(10,3,2)|}{2^{15}}.
\]

Let $s=2$, $k\ge4$. If the remainder is empty, the statement of the lemma follows immediately. Otherwise choose $G$ among $(k-1)$-dimensional subspaces of members of $\m R$ to maximize $\dim A_G$. We decompose $\m R$ into $\m R_1$ and $\m R_2$ as in Lemma \ref{lemma:upper-layer} and bound their sizes separately.  Put $d = \dim A_G - sk+1$. Analogously to Lemma \ref{lemma:upper-layer} we have $d \le k$. First suppose $1\le d<k$.
In \eqref{eq:binsecond-raw}, the first term and the $i=1$ term have the same factor, and $[k-1]+2^{k-1}[1]=[k]$.
After division by $2^{E_A}$, their sum is at most
\[
 \frac{[k][2k]^{k-2}[2k-1]}{2^{E_A}}
 \le\frac12(1-2^{-k}).
\]
Each summand with $2\le i\le k-1$ contributes at most
$2^{i^2-(k+1)i+k-1}\le2^{1-k}$.
The last term contributes at most $(1-2^{-k})^k$, since $|\widehat{\mathcal W}_k|\le[k]^k$.
The binomial estimate and $\binom{k}{2}\le2^{k-1}$ give
\[
 (1-2^{-k})^k
 \le1-k2^{-k}+\binom{k}{2}2^{-2k}
 \le1-\left(k-\frac12\right)2^{-k}.
\]
Consequently,
\begin{equation}\label{eq:binR2explicit}
 \begin{split}
 \frac{|\mathcal R_2|}{2^{E_A}}
 &\le\frac12(1-2^{-k})+(k-2)2^{1-k}+(1-2^{-k})^k\le\\
 &\le\frac32+(k-4)2^{-k}.
 \end{split}
\end{equation}
Adding $|\mathcal R_1|\le P_{k-1}2^{E_A}$ from Lemma \ref{lemma:bincounting} gives
\[
 \frac{|\mathcal R|}{2^{E_A}}
 \le P_{k-1}+\frac32+(k-4)2^{-k}.
\]
The same bound holds for $d\le0$, when Lemma~\ref{lemma:bincounting} gives $|\mathcal R|/2^{E_A}\le1$, and for $d=k$, when Lemmas~\ref{lemma:bincounting} and~\ref{lemma:binsecond} give $|\mathcal R|/2^{E_A}\le8\cdot2^{-k}+3\le7/2$.

For $k=4$, Claim~\ref{claim:B-size-2} now gives
\[
 \frac{|\mathcal R|}{2^{28}}
 \le P_3+\frac32=\frac{191}{42}<\frac{255}{56}
 <\frac{|\mathcal B_2(13,4,2)|}{2^{28}}.
\]
For $k\ge5$, we have $(k-4)2^{-k}\le1/16$ and $P_{k-1}\ge P_4=1024/315>13/4$.
Hence
\begin{align*}
 \frac{|\mathcal R|}{2^{E_A}}
 &\le P_{k-1}+\frac{25}{16}
 \le\frac32P_{k-1}-\frac1{16}\\
 &<\frac32P_{k-1}(1-2^{-2k})
 <\frac{|\mathcal B_2(N,k,2)|}{2^{E_A}}.
\end{align*}
Here $(3/2)P_{k-1}2^{-2k}\le21/4096<1/16$, and the last inequality is Claim~\ref{claim:B-size-2}.

\medskip

\noindent\textbf{Case II. $n < N$}

\noindent If $\m R = \varnothing$, the desired bound holds. Otherwise once again we choose $G$ as in the previous case, $d = \dim A_G - sk + 1 \le k$ and decompose $\m R$ into $\m R_1$ and $\m R_2$ with respect to $G$. We take $\m P$ to be a family of members of $\m R_2$ that avoid $G$ projected modulo $G$. Also let $\widehat{\m W}_1, \ldots, \widehat{\m W}_k$ be its spread decomposition. By Lemma \ref{lemma:binrecorded} with $r=s-1$, we have \begin{equation}\label{eq:binquotient-bound}
    |\widehat{\mathcal W}_k|\le\left(P_k+2^{1-(s-3)(k-1)}\right)2^{(s-1)k^2-k} = \left(2^{-k}P_k+2^{-(s-2)(k-1)}\right)2^{(s-1)k^2}.
\end{equation}

For $s=2$, we only have the case $n=3k$, so \cite[Theorem 1.3]{feng2026erdhosmatchingconjecturevector}, including its equality conditions, gives $|\mathcal R|\le|\ff|<|\mathcal A_2(k,2)|$.

Suppose $s\ge3$. If $d\le0$, Lemma~\ref{lemma:bincounting} gives $|\mathcal R|\le2^{E_A}$.
If $d=k$, Lemmas~\ref{lemma:bincounting} and~\ref{lemma:binsecond}, together with \eqref{eq:binquotient-bound}, give
\[
 \frac{|\mathcal R|}{2^{E_A}}
 \le(8+P_k)2^{-k}+3\cdot2^{-(s-2)(k-1)}
 \le\frac{35}{16}<3.
\]
Both cases follow from Claim~\ref{claim:A-size-2}.

If $1\le d\le k-2$, Lemmas~\ref{lemma:bincounting} and~\ref{lemma:binsecond}, together with inequality \eqref{eq:binquotient-bound}, give
\begin{align*}
 \frac{|\mathcal R|}{2^{E_A}}
 &\le P_{k-2}+P_k2^{-k}+\frac32\,2^{-(s-2)(k-1)}\le \\
 &\le P_k-(2P_{k-1}-3)2^{-k}
 \le P_k-2^{1-k}
 <P_k(1-2^{1-sk}).
\end{align*}
Here we used $2^{-(s-2)(k-1)}\le2^{1-k}$,
$P_{k-2}=P_{k-1}(1-2^{1-k})$,
$P_{k-1}+P_k2^{-k}=P_k$, and $P_{k-1}\ge8/3$.
The last inequality holds because $P_k < 7/2 < 2^6 \le 2 ^{sk-k}$.
Again Claim~\ref{claim:A-size-2} applies.

It remains to consider $d=k-1$.
Suppose first that $\nu(\mathcal P)\le s-2$.
Let $U$ be the span of a maximum matching in $\mathcal P$.
Then $\dim U\le(s-2)k$, and every member of $\widehat{\mathcal W}_k\subset\mathcal P$ meets $U$.
The degree bound \eqref{eq:binrecorddegrees}, with $r=s-1$, gives
\[
 |\widehat{\mathcal W}_k|
 \le\sum_{\ell\in\operatorname{Gr}(1,U)}|\widehat{\mathcal W}_k[\ell]|
 \le[(s-2)k][(s-1)k]^{k-1}
 \le2^{(s-1)k^2-k}.
\]
For $\mathcal R_1$, retain the factor $[sk-1]$ in \eqref{eq:binfirst-raw}:
\[
 \frac{|\mathcal R_1|}{2^{E_A}}
 \le\frac{[sk-1]\gauss{sk+k-2}{k-1}}{2^{E_A}}
 \le P_{k-1}(1-2^{1-sk}).
\]
Lemma~\ref{lemma:binsecond} therefore gives
\begin{align*}
 \frac{|\mathcal R|}{2^{E_A}}
 &\le P_{k-1}(1-2^{1-sk})+2^{-k}+2^{-(s-2)(k-1)}\le \\
 &\le P_{k-1}(1-2^{1-sk})+3\cdot2^{-k} <\\
 &<(P_{k-1}+P_k2^{-k})(1-2^{1-sk})
 =P_k(1-2^{1-sk}).
\end{align*}
The strict inequality uses $P_k(1-2^{1-sk})\ge85/28>3$.
Claim~\ref{claim:A-size-2} completes this case.

Suppose now that $\nu(\mathcal P)=s-1$.
Lift an $(s-1)$-matching, let $T$ be its span together with $G$.
Then $\dim T=sk-1$ and $\dim A_G=sk+k-2$.
Write $c=\dim T-\dim(T\cap A_G)$.
A lifted member meets $A_G$ in dimension at most $k-2$, so
\[
 2\le c\le n-\dim A_G\le s,\qquad
 \dim(T\cap A_G)=sk-1-c\ge s(k-1)-1\ge5.
\]
Every member of $\ff$ meets $T$.
Otherwise such a member $F$ and the lifted matching would be an $s$-matching whose span is disjoint from $G$.
The definition of $A_G$ would give $A_G\subset T+F$, whereas
$\dim((A_G+T)/T)=k-1+c>k$.

There are $2^{(sk-1-c)(k-1)}\gauss{k-1+c}{k-1}$ subspaces of $A_G$ of dimension $(k-1)$, that are disjoint from $A_G\cap T$.
Indeed, their images modulo $A_G\cap T$ are arbitrary $(k-1)$-spaces, each with $2^{(sk-1-c)(k-1)}$ lifts.
Through each such space $Y$, at most $[sk-1]-[sk-1-c]$ members of $\mathcal R_1$ lie outside $A_G$:
each is $Y+\ell$ for a line $\ell$ of $T$ outside $A_G\cap T$.
Through any other $(k-1)$-space of $A_G$, the total degree is at most $[sk-1]$, by \eqref{eq:bincountdegrees}.
These counts cover all of $\mathcal R_1$.
An outside member is counted through $F\cap A_G$; an inside member contains a $(k-1)$-space meeting $A_G\cap T$, since it meets $T$.
Summing gives
\begin{equation}\label{eq:binjoint}
 |\mathcal R_1|\le
 [sk-1]\gauss{sk+k-2}{k-1}
 -[sk-1-c]2^{(sk-1-c)(k-1)}\gauss{k-1+c}{k-1}.
\end{equation}

The first term is at most $P_{k-1}2^{E_A}$.
For the subtracted term, the product formula gives
\begin{align*}
 &\frac{[sk-1-c]2^{(sk-1-c)(k-1)}\gauss{k-1+c}{k-1}}{2^{E_A}}=\\
 &\quad=(1-2^{-(sk-1-c)})2^{-c}
       \prod_{j=1}^{k-1}\frac{1-2^{-(c+j)}}{1-2^{-j}}\ge\\
 &\quad\ge\frac{31}{32}\cdot\frac83\cdot\frac78\cdot\frac{15}{16}\,2^{-s}
 >\frac{33}{16}\,2^{-s}.
\end{align*}
Here $sk-1-c\ge5$ and $2\le c\le s$; we retained the first two factors of the product, and every remaining factor is at least one.
Thus
\[
 \frac{|\mathcal R_1|}{2^{E_A}}\le P_{k-1}-\frac{33}{16}\,2^{-s}.
\]

Unless $(s,k)=(3,3)$, we have $(s-2)(k-2)\ge2$, so $(s-2)(k-1)\ge s$.
Lemma~\ref{lemma:binsecond} and \eqref{eq:binquotient-bound} now give
\begin{align*}
 \frac{|\mathcal R|}{2^{E_A}}
 &\le P_{k-1}-\frac{33}{16}\,2^{-s}+P_k2^{-k}+2\cdot2^{-(s-2)(k-1)} = P_k -\frac{33}{16}\,2^{-s}+2\cdot2^{-(s-2)(k-1)}\le \\
 &\le P_k-\frac1{16}\,2^{-s}
 <P_k(1-2^{1-sk}).
\end{align*}
The last inequality follows from $s(k-1)\ge8$ and $P_k2^{1-sk}\le(7/256)2^{-s}$.
Claim~\ref{claim:A-size-2} proves the assertion.

For $(s,k)=(3,3)$, the special bound in Lemma~\ref{lemma:binrecorded} gives
$|\widehat{\mathcal W}_3|/2^{18}\le15/32$.
We use the same bound on the subtracted term in \eqref{eq:binjoint} and substitute $s=k=3$, $d=2$ into \eqref{eq:binsecond-raw}.
Since $\gauss{10}{2}=174\,251$, this gives
\begin{align*}
 \frac{|\mathcal R|}{2^{24}}
 &\le\frac{255(174\,251+3\cdot511+12\cdot511+16\cdot225)}{2^{24}}
       +\frac{15}{32}-\frac{33}{128}=\\
 &=\frac{50\,845\,524}{2^{24}}
 <\frac{97}{32}<\frac{85}{28}
 <\frac{|\mathcal A_2(3,3)|}{2^{24}},
\end{align*}
where the last inequality is Claim~\ref{claim:A-size-2}.
\end{proof}

\subsection{Lower layers of the approximation}

We now bound the lower layers using the same sum $J(n,k,s)$ as in Lemma~\ref{lemma:lower-layers}.
Recall that
\[
 \sum_{i=2}^{k-1}|\ff[\mathcal W_i]|
 \le J(n,k,s)=\sum_{i=2}^{k-1}[si]^i\gauss{n-i}{k-i}.
\]

\begin{lemma}\label{lemma:binlower}
We have
\[
 J(n,k,s)\le
 \begin{cases}
 \frac12\,2^{E_A},&n<N,\ s\ge3,\\
 2^{3-s}2^{E_A},&n=N,\ s\ge3,\\
 \frac{15}{16}\,2^{E_B},&n>N.
 \end{cases}
\]
For $s=2$ and $n=N =3k+1$, we also have
\[
 \frac{J(N,k,2)}{2^{E_A}}\le
 \begin{cases}5/3,&k=4,\\4/5,&k\ge5.\end{cases}
\]
\end{lemma}

\begin{proof}
By Lemma~\ref{lemma:gauss-2} and Claim~\ref{claim:exponent-small},
\begin{equation}\label{eq:binlower-sum}
 \frac{J(n,k,s)}{2^{\max\{E_A, E_B\}}}
 \le2^{-|n-N|}\sum_{i=2}^{k-1}P_{k-i}2^{i-s(i-1)(k-i)}.
\end{equation}
We first show that the sum decreases with $k$.
When $k$ increases by one, the ratio of the new summand to the old summand with the same index $i\le k-1$ is
\[
 \frac{P_{k+1-i}}{P_{k-i}}2^{-s(i-1)}
 =\frac{2^{-s(i-1)}}{1-2^{-(k+1-i)}}
 \le\frac43\,2^{-s}.
\]
The additional summand, with $i=k$, is $2^{1-s}$ times the last old summand.
Thus the new sum is at most
\[
 \left(\frac43\,2^{-s}+2^{1-s}\right)
 \sum_{i=2}^{k-1}P_{k-i}2^{i-s(i-1)(k-i)}
 \le\frac56\sum_{i=2}^{k-1}P_{k-i}2^{i-s(i-1)(k-i)}.
\]
At $k=3$, the sum equals $P_1 2^{2-s}=2^{3-s}$.
This proves the bounds for $s\ge3$ and $n\le N$, using $E_A \ge E_B$ and $2^{-|n-N|}\le1/2$ when $n<N$.
For $s=2$, its values at $k=4,5$ are
\[
 \frac{P_2}{4}+\frac{P_1}{2}=\frac53,
 \qquad
 \frac{P_3}{16}+\frac{P_2}{32}+\frac{P_1}{4}
 =\frac{65}{84}<\frac45.
\]
Monotonicity in $k$ gives the stated bounds for $n=N$ and $s=2$.

Let $n>N$, so $E_A <E_B$.
For $k\ge4$, the sum in \eqref{eq:binlower-sum} is largest at $s=2$, $k=4$, and hence
\[
 \frac{J(n,k,s)}{2^{E_B}}\le\frac12\cdot\frac53=\frac56<\frac{15}{16}.
\]
For $k=3$, $s\ge3$, the same bound gives at most $1/2$.
For $k=3$, $s=2$, we retain the exact single summand and use $n\ge11$:
\[
 \frac{J(n,3,2)}{2^{E_B}}
 =\frac{225[n-2]}{2^{2n-5}}
 <225\cdot2^{3-n}\le\frac{225}{256}<\frac{15}{16}.
\]
\end{proof}

\subsection{Case $s = 2, n = 3k+1$}

As noted at the beginning of this section, this case differs from the case $s \ge 3$. We start with a new bound on the number of members of $\ff$ that contain a fixed line.

\begin{lemma}\label{lemma:extensions-lines-2}
    Suppose $s=2$, $n=N=3k+1$, and $2\le t<k$. Let $\ff \subset \gr kn$ be an inclusion-maximal family satisfying $\nu(\ff) \le s$. If no subspace of dimension smaller than $t$ is a full core,
then every line $\ell$ satisfies
\begin{equation}\label{eq:binlinedegree}
 |\mathcal F[\ell]|\le P_{k-t}2^{E_A-t}.
\end{equation}
\end{lemma}

\begin{proof}
Repeat the extension argument of Lemma~\ref{lemma:extensions} until dimension $t$ is reached. At each step, maximality supplies an $s$-matching disjoint from the current non-full subspace whose span meets every member through that subspace. Its lines give at most $[sk]$ extensions. For $s=2$, $n=3k+1$, this yields $$ |\mathcal F[\ell]|\le[2k]^{t-1}\gauss{3k+1-t}{k-t}\le P_{k-t}2^{2k(t-1)+(k-t)(2k+1)}=P_{k-t}2^{E_A-t}.$$
\end{proof}

The following lemma is essentially a specific case of the main theorem. 

\begin{lemma}\label{lemma:binboundary}
Let $k\ge3$, $n=3k+1$, and let $\ff\subset\gr kn$ be inclusion-maximal with $\nu(\ff)\le2$ and $\mathcal K\ne\varnothing$.
Then
\[
 |\ff|\le|\mathcal B_2(n,k,2)|,
\]
with equality if and only if $\ff$ is a copy of $\mathcal B_2(n,k,2)$.
\end{lemma}
\begin{proof}
Suppose first that a line $p$ is a full core.
By the quotient argument preceding Lemma~\ref{lemma:binprojection}, the images modulo $p$ of members of $\ff$ disjoint from $p$ form a family $\mathcal H$ of $k$-spaces that satisfies $\nu(\m H) \le 1$. In other words, $\m H$ is an intersecting family, that is, any two members of $\m H$ meet in at least a line.
The quotient has dimension $n-1=3k>2k$.
Every image has $2^k$ lifts disjoint from $p$, so Theorem~\ref{thm:EKR-vec} gives
\[
 |\ff|\le\gauss{n-1}{k-1}+2^k|\mathcal H|
 \le\gauss{n-1}{k-1}+2^k\gauss{n-2}{k-1}
 =|\mathcal B_2(n,k,2)|.
\]
The last identity counts the members of $\mathcal B_2(n,k,2)$ according to whether they contain a fixed line of its defining two-space.
If equality holds, Theorem~\ref{thm:EKR-vec} implies that $\mathcal H$ consists of all $k$-spaces containing a fixed quotient line.
Let $S$ be the two-space lifting that line.
Every member of $\ff$ then meets $S$, and equality of sizes gives $\ff=\mathcal B_2(n,k,2)$ with defining space $S$.
Conversely, this construction attains equality.

Now suppose no line is a full core.
Choose a full core $H$ of minimum dimension $t$, so $2\le t<k$.
The span of $\mathcal C_1$ in decomposition \eqref{eq:bindecomposition} has dimension at most two, and hence $|\mathcal C_1|\le3$.
Lemmas~\ref{lemma:extensions-lines-2} and~\ref{lemma:binprojection} give
\begin{equation}\label{eq:binfulljoint}
 \frac{|\mathcal R|+|\ff[\mathcal C_1]|}{2^{E_A}}
 \le\frac52\,2^{t-k+1}+3P_{k-t}2^{-t}.
\end{equation}
Thus the same choice of $t$ bounds both the upper layer and the line part.

For $k\ge5$, the right side of \eqref{eq:binfulljoint} is at most
\[
 \frac52\,2^{t-k+1}+\frac{21}{2}\,2^{-t}.
\]
This is a convex function of $t$, so its maximum on $2\le t\le k-1$ occurs at an endpoint.
At $t=2$ it is at most $5/8+21/8=13/4$, and at $t=k-1$ it is at most $5/2+21/32<13/4$.
By Lemma~\ref{lemma:binlower} and \eqref{eq:bindecomposition},
\[
 \frac{|\ff|}{2^{E_A}}
 \le\frac{13}{4}+\frac45=\frac{81}{20}<\frac92.
\]
On the other hand, Claim~\ref{claim:B-size-2} gives, for every $k\ge4$,
\begin{equation}\label{eq:binboundaryBlower}
 \frac{|\mathcal B_2(N,k,2)|}{2^{E_A}}
 >\frac32 P_{k-1}(1-2^{-2k})
 \ge\frac32\cdot\frac{64}{21}\cdot\frac{255}{256}
 =\frac{255}{56}>\frac92.
\end{equation}
This proves the strict inequality for $k\ge5$.

For $k=4$, we have $t=2$ or $t=3$.
Use \eqref{eq:binprojection-raw}, with $|\widehat{\mathcal W}_4^H|\le[4]^4$, and divide by $2^{28}$.
For $t=2$, the first term and the $i=1$ term together are less than $1/2$.
The remaining terms are less than
\[
 \frac9{256},\qquad\frac{343}{16384},\qquad\frac1{16},
\]
respectively, and each is at most $1/16$.
Consequently, $|\mathcal R|/2^{28}<11/16$.
For $t=3$, the same count gives
\begin{align*}
 \frac{|\mathcal R|}{2^{28}}
 &<\frac7{16}+\frac12+\frac9{64}+\frac{343}{2048}
       +\left(\frac{15}{16}\right)^4<\\
 &<\frac7{16}+\frac12+\frac9{64}+\frac{11}{64}+\frac{13}{16}
 =\frac{33}{16}.
\end{align*}
By Lemma~\ref{lemma:extensions-lines-2}, the line part is at most $3P_2/4=2$ when $t=2$, and at most $3P_1/8=3/4$ when $t=3$.
Thus in both cases
\[
 \frac{|\mathcal R|+|\ff[\mathcal C_1]|}{2^{28}}
 \le\frac{45}{16}.
\]
Adding the lower layers and using \eqref{eq:binboundaryBlower}, we obtain
\[
 \frac{|\ff|}{2^{28}}
 \le\frac{45}{16}+\frac53=\frac{215}{48}<\frac92
 <\frac{|\mathcal B_2(13,4,2)|}{2^{28}}.
\]

Finally, let $k=3$.
Then $t=2$, and \eqref{eq:binprojection-raw} gives
\[
 |\mathcal R|
 \le3\cdot63^2+4\cdot63^2+9\cdot16\cdot63+7^3\cdot64
 =58\,807<\frac{15}{8}2^{15}.
\]
We count the line part and the remaining plane layer together.
The family $\mathcal C_1\cup\mathcal W_2$ is an antichain with matching number at most two.
Every line belongs to at most $[2\cdot 2]=15$ members of $\mathcal W_2$.
Indeed, a line in $\mathcal C_1$ belongs to none of them; otherwise, more than $15$ planes through a line would give a $15$-spread quotient link and allow another replacement at the $i=2$ stage.
By Lemma~\ref{lemma:extensions-lines-2}, every line is contained in at most $2^{14}$ members of $\ff$.
Every plane is contained in at most $[8]=255$ members.

We show that
\[
 |\ff[\mathcal C_1]|+|\ff[\mathcal W_2]|<2^{16}.
\]
If $\mathcal C_1=\varnothing$, use $|\mathcal W_2|\le225$ and $225\cdot255<2^{16}$.
If $\mathcal W_2=\varnothing$, use $|\mathcal C_1|\le3$ and $3\cdot2^{14}<2^{16}$.
Otherwise choose $p\in\mathcal C_1$ and $W\in\mathcal W_2$, and put $T=p+W$.
By the antichain property, $p\not\subset W$, so $\dim T=3$.
Every line of $\mathcal C_1$ lies in $T$, and every plane of $\mathcal W_2$ meets $T$.
Otherwise, together with $p$ and $W$, it would form a three-matching in $\mathcal C_1\cup\mathcal W_2$.
No plane of $\mathcal W_2$ contains a line of $\mathcal C_1$.
Hence every such plane contains one of the $7-|\mathcal C_1|$ remaining lines of $T$, giving
\[
 |\mathcal W_2|\le15(7-|\mathcal C_1|).
\]
Since $|\mathcal C_1|\le3$, it follows that
\begin{align*}
 |\ff[\mathcal C_1]|+|\ff[\mathcal W_2]|
 &\le |\mathcal C_1|2^{14}
       +15(7-|\mathcal C_1|)\cdot255\le \\
 &\le3\cdot2^{14}+60\cdot255
 =64\,452<2^{16}.
\end{align*}
Combining this with the bound for $\mathcal R$ and Claim~\ref{claim:B-size-2}, we obtain
\[
 \frac{|\ff|}{2^{15}}
 <\frac{15}{8}+2=\frac{31}{8}<\frac{63}{16}
 <\frac{|\mathcal B_2(10,3,2)|}{2^{15}}.
\]
Thus equality is possible only in the full-line case considered above.
\end{proof}

\subsection{Proof of the main theorem}
\begin{proof}[Proof of Theorem~\ref{thm:main} for $q=2$]
We may assume that $\ff$ is inclusion-maximal.
If $\ff$ is contained in a copy of either $\mathcal A_2(k,s)$ or $\mathcal B_2(n,k,s)$, Lemma~\ref{lemma:comparison-a-b-2} gives the bound and the stated equality conditions. 
Assume otherwise, and use the decomposition \eqref{eq:bindecomposition}.
Choose an $s$-space $S$ containing the span of $\mathcal C_1$. Put $$\ff' = \ff'_S = \{F \in \ff: \dim (F\cap S) \ge 1\}.$$ 
Then $\ff[\mathcal C_1]\subset\ff'_S$, so Lemma~\ref{lemma:stability-2} applies to the line part $\ff[\m C_1]$.
We once again distinguish three cases based on the value of $n$.

\medskip\noindent\textbf{Case I. $n<N$.}\par\nopagebreak[4]
\noindent For $s=2$, we have $n=3k$, and \cite[Theorem 1.3]{feng2026erdhosmatchingconjecturevector} gives the strict inequality because $\ff$ is not a copy of $\mathcal A_2(k,2)$.
Let $s\ge3$.
If $\mathcal K=\varnothing$, then $\ff=\mathcal R$, and Lemma~\ref{lemma:binremainder} suffices.
Otherwise, Lemmas~\ref{lemma:stability-2}, \ref{lemma:binremainder-bound-nonempty}, and~\ref{lemma:binlower}, together with Claim~\ref{claim:A-size-2}, give
\[
 \frac{|\ff|}{2^{E_A}}
 \le1+\frac32+\frac12=3
 <\frac{|\mathcal A_2(k,s)|}{2^{E_A}}.
\]

\medskip\noindent\textbf{Case II. $n=N$.}\par\nopagebreak[4]
\noindent If $\mathcal K=\varnothing$, then $\ff=\mathcal R$, and Lemma~\ref{lemma:binremainder} suffices.
If $s=2$ and $\mathcal K\ne\varnothing$, Lemma~\ref{lemma:binboundary} gives the strict inequality, since $\ff$ is not a copy of $\mathcal B_2(N,k,2)$.
Thus assume $s\ge3$ and $\mathcal K\ne\varnothing$.
By Lemmas~\ref{lemma:stability-2}, \ref{lemma:binremainder-bound-nonempty}, and~\ref{lemma:binlower},
\begin{align*}
 \frac{|\ff|}{2^{E_A}}
 &\le P_{k-1}(1-2^{2-s-k})+P_k2^{-k}
       +3\cdot2^{-(s-2)(k-1)}+2^{3-s}.
\end{align*}
Dividing by $P_{k-1}$ and using $P_k2^{-k}/P_{k-1}=1/(2^k-1)$ gives
\begin{align*}
 \frac{|\ff|}{P_{k-1}2^{E_A}}
 &\le1+\frac1{2^k-1}
       +2^{-s}\left(\frac8{P_{k-1}}-2^{2-k}\right)
       +\frac3{P_{k-1}}2^{-(s-2)(k-1)}\le \\
 &\le1+\frac1{2^k-1}-2^{-k-1}
       +\frac{1+3\cdot2^{1-k}}{P_{k-1}}.
\end{align*}
The second inequality follows by replacing $s$ with $3$: the coefficient $8/P_{k-1}-2^{2-k}$ is positive, and both terms depending on $s$ decrease as $s$ increases.
Since $P_{k-1}\ge8/3$ and $k\ge3$,
\[
 \frac1{2^k-1}-2^{-k-1}
 =\frac{2^k+1}{2^{k+1}(2^k-1)}\le\frac9{112},
 \qquad
 \frac{1+3\cdot2^{1-k}}{P_{k-1}}\le\frac{21}{32}.
\]
Consequently,
\[
 \frac{|\ff|}{P_{k-1}2^{E_A}}
 \le1+\frac9{112}+\frac{21}{32}
 =\frac{389}{224}
 <\frac74(1-2^{-9})
 <\frac{|\mathcal B_2(N,k,s)|}{P_{k-1}2^{E_A}},
\]
where the last inequality follows from Claim~\ref{claim:B-size-2}, using $s\ge3$ and $sk\ge9$.

\medskip\noindent\textbf{Case III. $n>N$.}\par\nopagebreak[4]
\noindent Lemmas~\ref{lemma:stability-2}, \ref{lemma:bin-large-n-remainder}, and~\ref{lemma:binlower} give
\[
 \frac{|\ff|}{2^{E_B}}
 \le(1-2^{-s})P_{k-1}+1+\frac{15}{16}.
\]
On the other hand, Claim~\ref{claim:B-size-2} gives
\begin{align*}
 \frac{|\mathcal B_2(n,k,s)|-|\ff|}{2^{E_B}}
 &>(1-2^{-s})P_{k-1}(1-2^{s+k-n})-\frac{31}{16}\ge\\
 &\ge\frac{63}{32}-\frac{31}{16}=\frac1{32}>0.
\end{align*}
For the second inequality, we used
$ (1-2^{-s})P_{k-1}\ge(3/4)(8/3)=2 $
and $s+k-n\le-sk\le-6$.

Thus every family outside the two constructions satisfies a strict inequality.
Lemma~\ref{lemma:comparison-a-b-2} identifies the larger construction in each range of $n$ and gives all the equality cases.
\end{proof}

\end{document}